\documentclass[11pt,a4paper]{article}
\usepackage[T1]{fontenc}
\usepackage{lmodern}
\usepackage{amsmath,amssymb,amsthm}
\newtheorem{theorem}{Theorem}[section]
\newtheorem{lemma}[theorem]{Lemma}
\newtheorem{corollary}[theorem]{Corollary}
\theoremstyle{definition}
\newtheorem{definition}[theorem]{Definition}
\newtheorem{remark}[theorem]{Remark}
\theoremstyle{plain}
\numberwithin{equation}{section}
\usepackage[margin=30mm]{geometry}
\usepackage[hidelinks]{hyperref}
\hypersetup{pdftitle={Exponential stabilization and spatial sign changes in one-dimensional thermoelasticity},pdfauthor={Piotr Michał Bies and Tomasz Cieślak}}
\begin{document}
\pagestyle{plain}
\begin{center}
{\LARGE\bfseries Exponential stabilization and spatial sign changes\\[2mm]
in one-dimensional thermoelasticity\par}
\vspace{6mm}
{\large Piotr Michał Bies\textsuperscript{1}\begingroup\renewcommand{\thefootnote}{\fnsymbol{footnote}}\footnotemark[1]\endgroup
\quad and\quad Tomasz Cieślak\textsuperscript{1,2}\begingroup\renewcommand{\thefootnote}{\fnsymbol{footnote}}\footnotemark[2]\endgroup\par}
\vspace{5mm}
{\small
\textsuperscript{1}Faculty of Mathematics and Information Sciences,\\
Warsaw University of Technology,\\
ul. Koszykowa 75, 00-662 Warsaw, Poland\par
\vspace{3mm}
\textsuperscript{2}Institute of Mathematics, Polish Academy of Sciences,\\
00-656 Warsaw, Poland\par}
\end{center}
\begingroup
\renewcommand{\thefootnote}{\fnsymbol{footnote}}
\footnotetext[1]{Piotr Michał Bies: \href{mailto:piotr.bies@pw.edu.pl}{\texttt{piotr.bies@pw.edu.pl}}.}
\footnotetext[2]{Tomasz Cieślak: \href{mailto:cieslak@impan.pl}{\texttt{cieslak@impan.pl}}.}
\endgroup
\setcounter{footnote}{0}

\begin{abstract}
We study the global weak solutions constructed by Winkler~\cite{Wrough} for the one-dimensional nonlinear thermoelastic system with fixed ends and thermally insulated boundaries. Winkler proved that, for weak initial data, the displacement and temperature converge to equilibrium in $L^\infty(0,\pi)$~\cite{Wasymptotics}. This convergence does not control the kinetic and elastic energies, so it does not determine whether the total mechanical energy is converted into heat. For more regular initial data the full conversion of mechanical energy into heat is established in \cite{BiesCieslakAsymptotics}. In the present paper, we show the full conversion of energy into heat also for less regular data.  The proof is based on a novel Lyapunov functional.

We also construct a global classical solution whose temperature converges uniformly to equilibrium while the number of spatial sign changes of its deviation from equilibrium tends to infinity as time tends to infinity. At each finite time, this deviation has only finitely many zeros.


\end{abstract}
\section{Introduction}
We consider the one-dimensional thermoelastic system
\begin{equation}\label{system}
\begin{cases}
u_{tt}-u_{xx}=\mu\theta_x,&x\in(0,\pi),\ t>0,\\
\theta_t-\theta_{xx}=\mu\theta u_{tx},&x\in(0,\pi),\ t>0,\\
u=0,\quad \theta_x=0,&x\in\{0,\pi\},\ t>0,\\
u(\cdot,0)=u_0,\quad u_t(\cdot,0)=u_1,\quad \theta(\cdot,0)=\theta_0,
\end{cases}
\end{equation}
where $\mu\neq0$. Replacing $u$ by $-u$, we may assume $\mu>0$.

In a pioneering study of one-dimensional nonlinear thermoelasticity, Slemrod~\cite{Slemrod} proved global existence and asymptotic stability of classical solutions for data close to equilibrium. Racke and Shibata~\cite{RackeShibata} subsequently obtained polynomial decay estimates for the Dirichlet problem. The constitutive assumptions in these works do not cover \eqref{system}.

In linear thermoelasticity, Henry, Perissinitto, and Lopes~\cite{HenryEtAl} studied the essential spectrum of the solution semigroup. Muñoz Rivera~\cite{MunozRivera} used energy estimates to prove exponential decay in one space dimension under homogeneous Dirichlet boundary conditions for both displacement and temperature.

For initial data satisfying
\begin{equation}\label{regular-data}
u_0\in H^2(0,\pi)\cap H_0^1(0,\pi),\quad
u_1\in H_0^1(0,\pi),\quad
\theta_0\in H^1(0,\pi),\quad
\min_{x\in[0,\pi]}\theta_0(x)>0,
\end{equation}
Bies and Cieślak~\cite{BiesCieslak} proved the existence and uniqueness of global regular solutions to \eqref{system} and showed that the temperature remains positive.
In a subsequent paper~\cite{BiesCieslakAsymptotics}, they proved that, as $t\to\infty$,
\[
u(t)\to 0 \quad\text{in }H_0^1(0,\pi),\qquad
u_t(t)\to 0 \quad\text{in }L^2(0,\pi),\qquad
\theta(t)\to \frac{E_0}{\pi} \quad\text{in }L^2(0,\pi),
\]
where $E_0$ is the initial total energy. The strong convergence of $u_x(t)$ and $u_t(t)$ in $L^2(0,\pi)$ implies that both the elastic and kinetic energies tend to zero. By conservation of energy, all the initial mechanical energy is therefore converted into heat as $t\to\infty$.
For initial data satisfying \eqref{regular-data}, Cieślak, Jendrej, and Stinner~\cite{CieslakJendrejStinner} determined the exponential rate at which regular solutions converge to this equilibrium.
Their estimates for the Fourier modes of the semigroup generated by the linearized system suggest that exponential convergence to equilibrium should also hold for less regular initial data.

Winkler~\cite[Theorem~1.2]{Wrough} constructed global weak solutions to \eqref{system} for initial data satisfying \eqref{data} below, allowing the initial temperature to be merely integrable.
For initial data in $H_0^1(0,\pi)\times L^2(0,\pi)\times L^2(0,\pi)$ with $\theta_0\geq0$, Winkler~\cite[Theorem~1.2]{Wwellposedness} proved uniqueness of weak solutions in the regularity class specified there.

Throughout the paper, the initial data satisfy
\begin{equation}\label{data}
u_0\in H_0^1(0,\pi),\quad u_1\in L^2(0,\pi),\quad
0\leq\theta_0\in L^1(0,\pi),\quad\theta_0\not\equiv0.
\end{equation}
The model conserves total energy. For the weak solutions considered below, this conservation law reads
\begin{equation}\label{total-energy}
E(t):=\frac12\|u_t(t)\|_{L^2(0,\pi)}^2+\frac12\|u_x(t)\|_{L^2(0,\pi)}^2
+\int_0^\pi\theta(x,t)\,\mathrm{d}x=E_0
\qquad\text{for a.e. }t>0,
\end{equation}
where $E_0$ is the initial total energy,
\[
E_0\mathrel{:=}\frac12\|u_1\|_{L^2(0,\pi)}^2
+\frac12\|(u_0)_x\|_{L^2(0,\pi)}^2
+\int_0^\pi\theta_0(x)\,\mathrm{d}x.
\]

For initial data satisfying \eqref{data}, Winkler~\cite[Theorem~1.1]{Wasymptotics} proved the existence of a global weak solution such that
\[
u(t)\to 0 \quad\text{in }L^\infty(0,\pi)\quad\text{as }t\to\infty,
\qquad
\theta(t)\to\theta_\infty \quad\text{in }L^\infty(0,\pi)\quad\text{as }t\to\infty,\ t\notin N,
\]
where $\theta_\infty>0$ is a constant and $N\subset(0,\infty)$ has Lebesgue measure zero.
These convergences alone do not imply that $u_t(t)$ and $u_x(t)$ tend to zero in $L^2(0,\pi)$. Thus they leave open whether all the initial mechanical energy is converted into heat, or equivalently, by \eqref{total-energy}, whether $\theta_\infty=E_0/\pi$.

We complement Winkler's result by proving that $(u(t),u_t(t),\theta(t))$ converges exponentially to $(0,0,E_0/\pi)$ in $H_0^1(0,\pi)\times L^2(0,\pi)\times L^2(0,\pi)$. The physical significance of convergence in this topology is that it accounts for the complete conversion of mechanical energy into heat as $t\to\infty$. Although diffusion acts directly only on the temperature, it also damps the vibrations of the string. In this sense, the long-time behavior of the entire coupled system reflects the parabolic nature of the heat equation.

Our first main result is the following.

\begin{theorem}[Exponential stabilization]\label{main}
Let $\mu>0$, assume \eqref{data}, and let $(u,\theta)$ be any global weak solution of \eqref{system} in the sense of Definition~\ref{weak}, with the additional properties \eqref{mechanical}--\eqref{energy} stated below.
Then the solution admits representatives such that
\begin{equation}\label{continuity}
\begin{aligned}
u&\in C((0,\infty);H_0^1(0,\pi)),\\
u_t&\in C((0,\infty);L^2(0,\pi)),\qquad
\theta\in C((0,\infty);L^2(0,\pi)).
\end{aligned}
\end{equation}
For every $t_1>0$, there exist $A_{t_1},\gamma_{t_1}>0$ such that
\begin{equation}\label{decay}
\|u_t(t)\|_{L^2(0,\pi)}^2+\|u_x(t)\|_{L^2(0,\pi)}^2+\Bigl\|\theta(t)-\frac{E_0}{\pi}\Bigr\|_{L^2(0,\pi)}^2
\leq A_{t_1} e^{-\gamma_{t_1}(t-t_1)}
\quad\text{for all }t\geq t_1.
\end{equation}
\end{theorem}

On the other hand, the spatial oscillations of the temperature reveal the influence of the hyperbolic component of \eqref{system}. For scalar parabolic equations in one space dimension, classical results of Matano~\cite{Matano} and Angenent~\cite{Angenent} show that, under suitable hypotheses, the number of spatial oscillations cannot increase with time. In our system, the temperature can converge uniformly to equilibrium while the number of spatial sign changes of its deviation from equilibrium tends to infinity.

Our second main result concerns spatial sign changes of the temperature relative to its limiting value.
For $f\in C([0,\pi];\mathbb{R})$, let $\mathfrak{z}(f)$ be the supremum of the integers $k\geq 0$ for which there exist points $0\leq x_0<\cdots<x_k\leq\pi$ satisfying $f(x_{{l}-1})f(x_{{l}})<0$ for every ${l}=1,\ldots,k$.

\begin{theorem}[Unbounded number of spatial sign changes]\label{signchanges}
Let $\mu>0$ and $\widetilde{\Theta}>0$ satisfy $\mu^2\widetilde{\Theta}>1$. There exist initial data $(u_0,u_1,\theta_0)$ compatible with the boundary conditions in \eqref{system}, for which \eqref{system} has a global classical solution with total energy $\pi\widetilde{\Theta}$. Its temperature satisfies
\[
\theta(x,t)\geq \frac{\widetilde{\Theta}}{2}\quad\text{for all }(x,t)\in[0,\pi]\times[0,\infty),
\qquad
\lim_{t\to\infty}\|\theta(\cdot,t)-\widetilde{\Theta}\|_{C([0,\pi])}=0.
\]
For every finite $t\geq 0$, the function $\theta(\cdot,t)-\widetilde{\Theta}$ has only finitely many zeros on $[0,\pi]$. Moreover,
\[
\lim_{t\to\infty}\mathfrak{z}\bigl(\theta(\cdot,t)-\widetilde{\Theta}\bigr)=+\infty.
\]
\end{theorem}
The proof of Theorem~\ref{signchanges} combines the method of lacunary series with sharper versions of the Fourier estimates obtained by Cieślak, Jendrej, and Stinner~\cite{CieslakJendrejStinner}.

{The paper is divided into two parts. In Part~\ref{part-stabilization}, we prove the asymptotic behavior stated in Theorem~\ref{main}. In Part~\ref{part-oscillations}, we show that the number of spatial oscillations of the temperature can tend to infinity, as stated in Theorem~\ref{signchanges}. In Section~\ref{section-weak-solutions}, we recall Winkler's existence result for global weak solutions~\cite[Theorem~1.2]{Wrough} and reformulate the weak equations in a form suited to our purposes in Remark~\ref{ourweak}. In Section~\ref{section-time-continuity}, we show that the regularity established by Winkler suffices to prove that solutions of \eqref{system} are continuous in the function spaces specified in \eqref{continuity}. Section~\ref{section-entropy} is devoted to proving that weak solutions satisfy the entropy equation stated in Corollary~\ref{entropy-corollary}. In Section~\ref{section-integral-operator}, we define an integral operator, which is then used in Section~\ref{section-lyapunov} to construct a Lyapunov functional. Using this functional, we prove the exponential convergence in \eqref{decay}.}

{Part~\ref{part-oscillations} begins in Section~\ref{technical-lemmas} with the proofs of two technical lemmas, which we use directly in the proof of Theorem~\ref{signchanges} in Section~\ref{section-signchanges-proof}. Section~\ref{analytic-fourier-spaces} introduces analytic Gevrey--Sobolev spaces and establishes two lemmas concerning these spaces, both used in the proof of Lemma~\ref{nonlinear-profile}. In Section~\ref{linearized-spectrum}, we linearize system \eqref{system} and study the Fourier modes of solutions to the linearized system. In Section~\ref{section-nonlinear-profile}, we prove Lemma~\ref{nonlinear-profile}, which constructs solutions for Theorem~\ref{signchanges}. In the final section, we complete the proof of Theorem~\ref{signchanges} by showing that suitably chosen solutions from Lemma~\ref{nonlinear-profile} satisfy its assertions.}

\part{Exponential stabilization}\label{part-stabilization}

This part is devoted to proving Theorem~\ref{main}.

\section{Weak solutions}\label{section-weak-solutions}

The following consequences of Winkler's existence theorem will be used.
\begin{theorem}[Winkler {\cite[Theorem 1.2]{Wrough}}, specialized form]\label{winkler}
Assume \eqref{data}. There exists a global weak solution in the sense of Definition~\ref{weak} of \eqref{system} such that
\begin{equation}\label{mechanical}
u\in L^\infty(0,\infty;H_0^1(0,\pi)),\qquad
u_t\in L^\infty(0,\infty;L^2(0,\pi)),
\end{equation}
\begin{equation}\label{thermal}
\theta\in L^2_{\mathrm{loc}}((0,\infty);H^1(0,\pi)).
\end{equation}
For every $t_1>0$, there are constants $c_{t_1},C_{t_1}>0$ satisfying
\begin{equation}\label{bounds}
c_{t_1}\leq\theta(x,t)\leq C_{t_1}
\quad\text{for a.e. }(x,t)\in(0,\pi)\times(t_1,\infty).
\end{equation}
Moreover,
\begin{equation}\label{energy}
\frac12\|u_t(t)\|_{L^2(0,\pi)}^2+\frac12\|u_x(t)\|_{L^2(0,\pi)}^2+\int_0^\pi\theta(t)\,\mathrm{d}x=E_0
\quad\text{for a.e. }t>0.
\end{equation}
\end{theorem}

Winkler uses the following definition in \cite[Definition 1.1]{Wrough}. We specialize it to $f(\theta)\mathrel{:=}\mu\theta$ with the sign convention of \eqref{system}.

\begin{definition}[Global weak solution]\label{weak}
For $u_0,u_1,\theta_0\in L^1(0,\pi)$, a pair $(u,\theta)$ is a global weak solution of \eqref{system} if
\begingroup
\begin{equation*}
\begin{aligned}
u&\in C([0,\infty);L^1(0,\pi))
\cap L^1_{\mathrm{loc}}([0,\infty);W_0^{1,1}(0,\pi)),\\
\theta&\in L^1_{\mathrm{loc}}([0,\infty);W^{1,1}(0,\pi)),
\end{aligned}
\end{equation*}
\endgroup
$\theta\geq0$ a.e., and
\begingroup
\begin{equation*}
u_t,\ \theta_x,\ \theta_x u_t,\ \theta u_t
\in L^1_{\mathrm{loc}}([0,\pi]\times[0,\infty)).
\end{equation*}
\endgroup
Furthermore,
\begin{equation}\label{weakwave}
\begin{aligned}
&\int_0^\infty\!\!\int_0^\pi u\varphi_{tt}\,\mathrm{d}x\,\mathrm{d}t
-\int_0^\pi u_1\varphi(\cdot,0)\,\mathrm{d}x
+\int_0^\pi u_0\varphi_t(\cdot,0)\,\mathrm{d}x\\
&\qquad=-\int_0^\infty\!\!\int_0^\pi u_x\varphi_x\,\mathrm{d}x\,\mathrm{d}t
+\mu\int_0^\infty\!\!\int_0^\pi\theta_x\varphi\,\mathrm{d}x\,\mathrm{d}t
\end{aligned}
\end{equation}
for every $\varphi\in C_c^\infty((0,\pi)\times[0,\infty))$, and
\begin{equation}\label{weakheat}
\begin{aligned}
&-\int_0^\infty\!\!\int_0^\pi\theta\psi_t\,\mathrm{d}x\,\mathrm{d}t
-\int_0^\pi\theta_0\psi(\cdot,0)\,\mathrm{d}x\\
&\qquad=-\int_0^\infty\!\!\int_0^\pi\theta_x\psi_x\,\mathrm{d}x\,\mathrm{d}t
-\mu\int_0^\infty\!\!\int_0^\pi\theta_x u_t\psi\,\mathrm{d}x\,\mathrm{d}t
-\mu\int_0^\infty\!\!\int_0^\pi\theta u_t\psi_x\,\mathrm{d}x\,\mathrm{d}t
\end{aligned}
\end{equation}
for every $\psi\in C_c^\infty([0,\pi]\times[0,\infty))$.
\end{definition}

Define the bounded linear operator $D_D\colon L^2(0,\pi)\to H^{-1}(0,\pi)$ by
\[
\langle D_D F,\phi\rangle_{H^{-1}}
\mathrel{:=}-\int_0^\pi F\phi_x\,\mathrm{d}x,
\qquad \phi\in H_0^1(0,\pi).
\]
Similarly, define $D_N\colon L^2(0,\pi)\to(H^1(0,\pi))^*$ by
\[
\langle D_N F,\psi\rangle_{(H^1)^*}
\mathrel{:=}-\int_0^\pi F\psi_x\,\mathrm{d}x,
\qquad \psi\in H^1(0,\pi).
\]
We adapt Definition~\ref{weak} to our purposes in the next remark.

\begin{remark}[Weak formulation used below]\label{ourweak}
Let $(u,\theta)$ be a solution as in Theorem~\ref{winkler}. The weak identities \eqref{weakwave}--\eqref{weakheat} are equivalent to the following conditions
\begin{align}
u_{tt}
&=D_Du_x+\mu\theta_x,
&&\text{in }H^{-1}(0,\pi),\label{variational-wave}\\
\theta_t
&=D_N(\theta_x+\mu\theta u_t)-\mu\theta_x u_t,
&&\text{in }(H^1(0,\pi))^*,\label{variational-heat}
\end{align}
for a.e. $t>0$, together with the initial traces
\begingroup
\begin{equation*}
\begin{aligned}
u(t)&\to u_0 &&\text{in }L^1(0,\pi),\\
\int_0^\pi u_t(t)\eta\,\mathrm{d}x&\to\int_0^\pi u_1\eta\,\mathrm{d}x
&&\text{for every }\eta\in C_c^\infty(0,\pi),\\
\int_0^\pi\theta(t)\zeta\,\mathrm{d}x&\to\int_0^\pi\theta_0\zeta\,\mathrm{d}x
&&\text{for every }\zeta\in C^\infty([0,\pi]),
\end{aligned}\qquad t\to0^+.
\end{equation*}
\endgroup
\end{remark}

\section{Time continuity of solutions}\label{section-time-continuity}

We prove \eqref{continuity} in this section. We will use this continuity later in the proof of the main result.

\begin{lemma}\label{timecontinuity}
Let $(u,\theta)$ satisfy the hypotheses of Theorem~\ref{main}. Then $u$, $u_t$, and $\theta$ admit representatives such that
\[
\begin{aligned}
u&\in C((0,\infty);H_0^1(0,\pi)),\\
u_t&\in C((0,\infty);L^2(0,\pi)),\qquad
\theta\in C((0,\infty);L^2(0,\pi)).
\end{aligned}
\]
\end{lemma}

\begin{proof}
First, we show that $\theta$ is continuous in time.
Let us fix $a,b$ such that $0<a<b<\infty$.
Let us take $\psi\in H^1(0,\pi)$ as a test function in \eqref{variational-heat}.
By the definition of $D_N$, H\"older's inequality, and the embedding $H^1(0,\pi)\hookrightarrow L^\infty(0,\pi)$, for a.e. $t\in(a,b)$ we have
\[
\begin{aligned}
\bigl|\langle\theta_t,\psi\rangle_{(H^1)^*}\bigr|
&\leq \Bigl(\|\theta_x\|_{L^2(0,\pi)}
   +\mu\|\theta\|_{L^\infty(0,\pi)}\|u_t\|_{L^2(0,\pi)}\\
&\qquad {}+ C\mu\|\theta_x\|_{L^2(0,\pi)}\|u_t\|_{L^2(0,\pi)}\Bigr)
   \|\psi\|_{H^1(0,\pi)}.
\end{aligned}
\]
Taking the supremum over $\|\psi\|_{H^1(0,\pi)}\leq 1$, we obtain
\[
\begin{aligned}
\|\theta_t\|_{(H^1(0,\pi))^*}
&\leq \|\theta_x\|_{L^2(0,\pi)}
   +\mu\|\theta\|_{L^\infty(0,\pi)}\|u_t\|_{L^2(0,\pi)}\\
&\quad + C\mu\|\theta_x\|_{L^2(0,\pi)}\|u_t\|_{L^2(0,\pi)}
\end{aligned}
\]
for a.e. $t\in(a,b)$.
Combining this estimate with \eqref{mechanical}--\eqref{bounds} yields
\[
\theta_t\in L^2\bigl(a,b;(H^1(0,\pi))^*\bigr).
\]

By \eqref{thermal}, we also have $\theta\in L^2(a,b;H^1(0,\pi))$.
The Lions--Magenes lemma \cite[Chapter~1, Theorem~3.1]{LionsMagenes}, applied to the Gelfand triple
\[
H^1(0,\pi)\hookrightarrow L^2(0,\pi)\hookrightarrow (H^1(0,\pi))^*,
\]
gives a representative $\theta\in C([a,b];L^2(0,\pi))$. Since $a,b$ are arbitrary and the continuous representatives agree on overlapping intervals, we obtain $\theta\in C((0,\infty);L^2(0,\pi))$.

We now prove that the displacement is continuous in time.
Let $(\eta_n)_{n\geq 1}$ be the orthonormal sine basis of $L^2(0,\pi)$, given by $\eta_n(x)\mathrel{:=}\sqrt{2/\pi}\sin(nx)$.
Let us denote the Fourier coefficients by
\[
u_n\mathrel{:=}(u,\eta_n)_{L^2(0,\pi)},\qquad
F_n\mathrel{:=}(\mu\theta_x,\eta_n)_{L^2(0,\pi)}.
\]
Then, by \eqref{variational-wave}, $u_n$ and $F_n$ satisfy
\[
u_n''+n^2u_n=F_n\qquad\text{for a.e. }t\in[a,b].
\]
Multiplying this equation by $u_n'$ gives
\[
\frac{1}{2}\frac{\mathrm{d}}{\mathrm{d}t}\left(|u_n'|^2+n^2|u_n|^2\right)
= F_nu_n'\qquad\text{for a.e. }t\in[a,b].
\]
By \eqref{mechanical}, there exists a time $s\in[a,b]$ such that $u(\cdot,s)\in H_0^1(0,\pi)$ and $u_t(\cdot,s)\in L^2(0,\pi)$.

Fix $t\in[a,b]$. Integrating from $s$ to $t$ and applying Young's inequality, we obtain
\[
\begin{aligned}
\frac{1}{2}&\left(|u_n'(t)|^2+n^2|u_n(t)|^2\right)\\
&=\frac{1}{2}\left(|u_n'(s)|^2+n^2|u_n(s)|^2\right)
+\int_s^t F_n(v)u_n'(v)\,\mathrm{d}v\\
&\leq\frac{1}{2}\left(|u_n'(s)|^2+n^2|u_n(s)|^2\right)
+(b-a)\int_a^b |F_n(v)|^2\,\mathrm{d}v
+\frac{1}{4}\sup_{[a,b]}|u_n'|^2.
\end{aligned}
\]
Taking the supremum over $t\in[a,b]$ yields
\[
\frac{1}{4}\sup_{[a,b]}\left(|u_n'|^2+n^2|u_n|^2\right)
\leq \frac{1}{2}\left(|u_n'(s)|^2+n^2|u_n(s)|^2\right)
+(b-a)\int_a^b |F_n(v)|^2\,\mathrm{d}v.
\]
Fix $N\in\mathbb{N}$. Summing these inequalities for $n=1,\ldots,N$, we obtain
\[
\begin{aligned}
\frac{1}{4}\sum_{n=1}^N &\sup_{[a,b]}\left(|u_n'|^2+n^2|u_n|^2\right)\\
&\leq \frac{1}{2}\sum_{n=1}^N\left(|u_n'(s)|^2+n^2|u_n(s)|^2\right)
+(b-a)\int_a^b\sum_{n=1}^N |F_n(v)|^2\,\mathrm{d}v\\
&\leq \frac{1}{2}\left(\|u_t(\cdot,s)\|_{L^2(0,\pi)}^2
+\|u_x(\cdot,s)\|_{L^2(0,\pi)}^2\right)
+(b-a)\|\mu\theta_x\|_{L^2((a,b)\times(0,\pi))}^2.
\end{aligned}
\]
The last inequality follows from Parseval's identity for the sine basis and the identity
$\sum_{n=1}^{\infty}n^2|u_n(s)|^2=\|u_x(\cdot,s)\|_{L^2(0,\pi)}^2$ for $u(\cdot,s)\in H_0^1(0,\pi)$.

Letting $N\to\infty$, we obtain
\[
\sum_{n=1}^{\infty}\sup_{[a,b]}\left(|u_n'|^2+n^2|u_n|^2\right)<\infty.
\]
Hence, the series
\[
\sum_{n=1}^{\infty}u_n\eta_n
\qquad\text{and}\qquad
\sum_{n=1}^{\infty}u_n'\eta_n
\]
converge in $C([a,b];H_0^1(0,\pi))$ and $C([a,b];L^2(0,\pi))$, respectively.
For almost every $t\in[a,b]$, these series represent $u(\cdot,t)$ and $u_t(\cdot,t)$, respectively, by completeness of the sine basis in $L^2(0,\pi)$. Their limits therefore give continuous representatives of $u$ and $u_t$ on $[a,b]$ in the respective spaces. Since $[a,b]\subset(0,\infty)$ is arbitrary and the representatives agree on overlapping intervals by continuity, this proves the asserted time continuity on $(0,\infty)$.

\end{proof}

\section{Entropy identity}\label{section-entropy}

The argument follows the renormalization approach introduced by DiPerna and Lions~\cite{DiPernaLions} for weak solutions. On every time interval bounded away from zero, the temperature is bounded above and away from zero by \eqref{bounds}. We use these bounds to derive a weak evolution identity for $\gamma(\theta)$ whenever $\gamma$ is twice continuously differentiable on the range specified by the bounds. The proof uses Steklov averages to justify testing the weak temperature equation with a function of the temperature.

Taking $\gamma=\log$ gives an evolution equation for the logarithmic temperature. Testing it with the constant function $1$ eliminates the spatial divergence term and expresses the time derivative of the spatial mean of $\log\theta$ in terms of the squared $L^2(0,\pi)$ norm of its spatial derivative. We use this identity to compute the time derivative of the geometric mean of the temperature in the construction of the Lyapunov functional.

\begin{lemma}[An identity for $\gamma(\theta)$]\label{entropy-chain-rule}
Let $(u,\theta)$ satisfy the hypotheses of Theorem~\ref{main}. Fix $t_1>0$, and choose $0<c<C$ such that $c\leq\theta\leq C$ almost everywhere on $(t_1,\infty)\times(0,\pi)$, as permitted by \eqref{bounds}.
Then for every $\gamma\in C^2([c,C])$,
\begin{equation}\label{gamma-temperature-identity}
\begin{aligned}
\partial_t\gamma(\theta)
&=D_N\bigl(\gamma'(\theta)(\theta_x+\mu\theta u_t)\bigr)\\
&\quad-\mu\gamma'(\theta)\theta_x u_t
-\gamma''(\theta)\theta_x(\theta_x+\mu\theta u_t)
\end{aligned}
\end{equation}
in $(H^1(0,\pi))^*$ for almost every $t>t_1$.
\end{lemma}

\begin{proof}
We write \eqref{variational-heat} as
\[
\theta_t=D_N A+B,\qquad
A\mathrel{:=}\theta_x+\mu\theta u_t,\qquad B\mathrel{:=}-\mu\theta_x u_t,
\]
in $(H^1(0,\pi))^*$ for almost every $t>t_1$.

We use Steklov averages in time, following Winkler's proof of Lemma~7.2 in \cite{Wrough}.
For $h>0$, define the forward Steklov average of $f=\theta,A,B$ by
\[
(S_h f)(t)\mathrel{:=}\frac{1}{h}\int_t^{t+h}f(z)\,\mathrm{d}z,
\qquad t>t_1.
\]
Averaging the temperature equation in time gives
\[
S_h(\theta_t)=\partial_t(S_h\theta)=D_N(S_h A)+S_h B
\]
in $(H^1(0,\pi))^*$ for almost every $t>t_1$.

Let $\psi\in C_c^\infty([0,\pi]\times(t_1,\infty))$. We test this equation with $\gamma'(S_h\theta)\psi$, which belongs to $L^2(t_1,\infty;H^1(0,\pi))$ by the spatial Sobolev chain rule, the boundedness of $\gamma'$ and $\gamma''$ on $[c,C]$, and the compact time support of $\psi$.
We obtain
\begin{equation}\label{tested-temperature}
\begin{aligned}
&\int_{t_1}^\infty
\bigl\langle \partial_t(S_h\theta),\gamma'(S_h\theta)\psi\bigr\rangle_{(H^1)^*}\,\mathrm{d}t\\
&=-\int_{t_1}^\infty\!\!\int_0^\pi (S_h A)\gamma''(S_h\theta)S_h(\theta_x)\psi\,\mathrm{d}x\,\mathrm{d}t\\
&\quad-\int_{t_1}^\infty\!\!\int_0^\pi (S_h A)\gamma'(S_h\theta)\partial_x\psi\,\mathrm{d}x\,\mathrm{d}t
+\int_{t_1}^\infty\!\!\int_0^\pi (S_h B)\gamma'(S_h\theta)\psi\,\mathrm{d}x\,\mathrm{d}t.
\end{aligned}
\end{equation}
We wish to pass to the limit as $h\to0^+$.
Let us consider the left-hand side of the above equality.
After integration by parts in time, we obtain
\[
\begin{aligned}
\int_{t_1}^\infty
\bigl\langle \partial_t(S_h\theta),\gamma'(S_h\theta)\psi\bigr\rangle_{(H^1)^*}\,\mathrm{d}t
&=-\int_{t_1}^\infty\!\!\int_0^\pi
\gamma(S_h\theta)\,\partial_t\psi\,\mathrm{d}x\,\mathrm{d}t\\
&\xrightarrow[h\to0^+]{}
-\int_{t_1}^\infty\!\!\int_0^\pi
\gamma(\theta)\,\partial_t\psi\,\mathrm{d}x\,\mathrm{d}t.
\end{aligned}
\]
Indeed, on any compact time interval $J\subset(t_1,\infty)$ containing the time support of $\psi$, the Steklov averages $S_h\theta$ converge strongly to $\theta$ in $L^2(J\times(0,\pi))$. Since $\gamma$ is Lipschitz on $[c,C]$, the same convergence holds for $\gamma(S_h\theta)$ to $\gamma(\theta)$, and the limit follows by the Cauchy--Schwarz inequality.

Next, let us consider the first integral on the right-hand side of \eqref{tested-temperature}.
Let us calculate the difference between this integral and its proposed limit:
\[
\begin{aligned}
&-\int_{t_1}^\infty\!\!\int_0^\pi
(S_h A)\gamma''(S_h\theta)S_h(\theta_x)\psi\,\mathrm{d}x\,\mathrm{d}t
+\int_{t_1}^\infty\!\!\int_0^\pi A\gamma''(\theta)\theta_x\psi\,\mathrm{d}x\,\mathrm{d}t\\
&\quad=-\int_J\!\!\int_0^\pi
\gamma''(S_h\theta)\bigl((S_h A)S_h(\theta_x)-A\theta_x\bigr)\psi\,\mathrm{d}x\,\mathrm{d}t\\
&\qquad\phantom{=}-\int_J\!\!\int_0^\pi
\bigl(\gamma''(S_h\theta)-\gamma''(\theta)\bigr)A\theta_x\psi\,\mathrm{d}x\,\mathrm{d}t =: I_1+I_2.
\end{aligned}
\]
By the Cauchy--Schwarz inequality and the boundedness of $\gamma''$ on $[c,C]$, the strong convergence of $S_h A$ to $A$ and of $S_h(\theta_x)$ to $\theta_x$ in $L^2(J\times(0,\pi))$ gives
$\gamma''(S_h\theta)\bigl((S_h A)S_h(\theta_x)-A\theta_x\bigr)\to 0$ in $L^1(J\times(0,\pi))$.
Since $\psi$ is bounded, $I_1\to0$ as $h\to0^+$.

To estimate $I_2$, we use pointwise convergence.
By Fubini's theorem and the Lebesgue differentiation theorem in time, $S_h\theta\to\theta$ almost everywhere on $J\times(0,\pi)$.
By continuity of $\gamma''$, it follows that
\begin{equation}\label{entropy-fixed-product-ae}
\bigl(\gamma''(S_h\theta)-\gamma''(\theta)\bigr)A\theta_x\psi
\xrightarrow[h\to0^+]{}0
\qquad\text{a.e. on }J\times(0,\pi).
\end{equation}
The left-hand side of \eqref{entropy-fixed-product-ae} is bounded in absolute value by $2\|\gamma''\|_{L^\infty([c,C])}|A\theta_x|\,|\psi|$.
This bound is integrable on $J\times(0,\pi)$ since $A,\theta_x\in L^2(J\times(0,\pi))$ and $\psi$ is bounded.
Thus \eqref{entropy-fixed-product-ae} and the dominated convergence theorem give $I_2\to0$ as $h\to0^+$.
These convergences show that
\[
-\int_{t_1}^\infty\!\!\int_0^\pi
(S_h A)\gamma''(S_h\theta)S_h(\theta_x)\psi\,\mathrm{d}x\,\mathrm{d}t
\xrightarrow[h\to0^+]{}
-\int_{t_1}^\infty\!\!\int_0^\pi
A\gamma''(\theta)\theta_x\psi\,\mathrm{d}x\,\mathrm{d}t.
\]

Let us consider the second integral on the right-hand side of \eqref{tested-temperature}.
Since $\gamma'$ is Lipschitz on $[c,C]$ and $S_h\theta\to\theta$ strongly in $L^2(J\times(0,\pi))$, we have $\gamma'(S_h\theta)\to\gamma'(\theta)$ strongly in the same space.
Together with the strong convergence of $S_h A$ to $A$ in $L^2(J\times(0,\pi))$ and the boundedness of $\partial_x\psi$, the Cauchy--Schwarz inequality gives
\[
-\int_{t_1}^\infty\!\!\int_0^\pi (S_h A)\gamma'(S_h\theta)\partial_x\psi\,\mathrm{d}x\,\mathrm{d}t
\xrightarrow[h\to0^+]{}
-\int_{t_1}^\infty\!\!\int_0^\pi A\gamma'(\theta)\partial_x\psi\,\mathrm{d}x\,\mathrm{d}t.
\]
The third integral on the right-hand side of \eqref{tested-temperature} converges similarly, since $S_h B\to B$ in $L^1(J\times(0,\pi))$ and $\gamma'(S_h\theta)\psi$ is uniformly bounded and converges almost everywhere to $\gamma'(\theta)\psi$.

Since $\psi$ was arbitrary and $C^\infty([0,\pi])$ is dense in $H^1(0,\pi)$, the limiting identity identifies the distributional time derivative of $\gamma(\theta)$ with the right-hand side of \eqref{gamma-temperature-identity}.
This right-hand side belongs to $L^1_{\mathrm{loc}}((t_1,\infty);(H^1(0,\pi))^*)$, so \eqref{gamma-temperature-identity} holds in $(H^1(0,\pi))^*$ for almost every $t>t_1$.
\end{proof}

Let $\tau\mathrel{:=}\log\theta$.
Applying Lemma~\ref{entropy-chain-rule} with $\gamma=\log$ yields the following corollary.

\begin{corollary}\label{entropy-corollary}
Let $(u,\theta)$ be a weak solution as in Theorem~\ref{main}. Then its logarithmic temperature $\tau=\log\theta$ satisfies
\begin{equation}\label{log-temperature}
\tau_t=D_N(\tau_x+\mu u_t)+|\tau_x|^2
\end{equation}
in $(H^1(0,\pi))^*$ for almost every $t>0$.
\end{corollary}

\section{The integral operator}\label{section-integral-operator}

In this section, we introduce an integral operator used to construct the Lyapunov functional. We then use this functional to establish the decay estimate \eqref{decay}.
For $h\in L^2(0,\pi)$, define
\begin{equation}\label{integral-operator}
(Ph)(x)\mathrel{:=}-\int_0^x h(y)\,\mathrm{d}y
+\frac{1}{\pi}\int_0^\pi(\pi-y)h(y)\,\mathrm{d}y,
\qquad x\in[0,\pi].
\end{equation}
Then $Ph\in H^1(0,\pi)$, $(Ph)_x=-h$ in the weak sense, and $\int_0^\pi Ph\,\mathrm{d}x=0$. Moreover,
\[
\|Ph\|_{L^2(0,\pi)}\leq\|h\|_{L^2(0,\pi)},\qquad
\|Ph\|_{L^\infty(0,\pi)}\leq C_P\|h\|_{L^2(0,\pi)},\qquad
C_P\mathrel{:=}\sqrt{\pi}.
\]
We now seek to extend $P$ to the whole dual space $(H^1(0,\pi))^*$.
Let $L_0^2(0,\pi)$ denote the subspace of $L^2(0,\pi)$ consisting of functions with zero mean.
Define a bounded linear operator $G\colon L_0^2(0,\pi)\to H_0^1(0,\pi)$ by
\[
(Gf)(x)\mathrel{:=}\int_0^x f(y)\,\mathrm{d}y,
\qquad x\in[0,\pi].
\]
We define $P\colon (H^1(0,\pi))^*\to L_0^2(0,\pi)$ by the identity
\[
(Ph,f)_{L^2(0,\pi)}\mathrel{:=}\langle h,Gf\rangle_{(H^1)^*}
\qquad\text{for all }h\in(H^1(0,\pi))^*,\ f\in L_0^2(0,\pi).
\]
This extends the operator $P$ defined in \eqref{integral-operator}.

Let $(u,\theta)$ be a weak solution of \eqref{system} given by Theorem~\ref{winkler}.
Then, for almost every $t>0$, we have
\[
P(u_{xx})=-u_x,\qquad
P(\theta_x)=-(\theta-\overline{\theta}),\qquad
\overline{\theta}(t)\mathrel{:=}\frac{1}{\pi}\int_0^\pi\theta(x,t)\,\mathrm{d}x.
\]
Set $z\mathrel{:=}P(u_t)$. Applying $P$ to \eqref{variational-wave} and using the identities above, we obtain
\begin{equation}\label{z-derivatives}
z_x=-u_t,\qquad z_t=-u_x-\mu(\theta-\overline{\theta}).
\end{equation}
Let us note that $z\in C((0,\infty);H^1(0,\pi))$ and
$z_t\in L^\infty(t_1,\infty;L^2(0,\pi))$ for every $t_1>0$.

\section{Lyapunov functional}\label{section-lyapunov}

We begin with an energy functional obtained by subtracting $\pi$ times the geometric mean of the temperature from the conserved total energy. This functional controls the mechanical energy and the spatial fluctuations of the logarithmic temperature. Its time derivative provides thermal dissipation. To control the mechanical energy in the derivative estimate as well, we add two correction terms, one of which uses the integral operator from the preceding section. The resulting Lyapunov functional yields the exponential decay estimate \eqref{decay}.

For $t>0$, set
\[
\overline{\tau}(t)\mathrel{:=}\frac{1}{\pi}\int_0^\pi \tau(x,t)\,\mathrm{d}x.
\]
Since $\tau=\log\theta$, $e^{\overline{\tau}(t)}$ is the geometric mean of $\theta(\cdot,t)$ over $(0,\pi)$.
We introduce the functional
\[
\mathcal{F}(t)\mathrel{:=}\frac12\|u_t(t)\|_{L^2(0,\pi)}^2
+\frac12\|u_x(t)\|_{L^2(0,\pi)}^2+\int_0^\pi\theta(x,t)\,\mathrm{d}x
-\pi e^{\overline{\tau}(t)}=E_0-\pi e^{\overline{\tau}(t)}.
\]
Recall that $E_0$ is the conserved value of the total energy in \eqref{total-energy}.
We now prove the following lemma about $\mathcal{F}$.

\begin{lemma}
Let $(u,\theta)$ be a weak solution as in Theorem~\ref{main}. Fix $t_1>0$ and choose constants $0<c<C$ as in \eqref{bounds} so that
\[
c\leq\theta(x,t)\leq C
\qquad\text{for a.e. }(x,t)\in(0,\pi)\times(t_1,\infty).
\]
Suppressing the time argument, we obtain the following two estimates for almost every $t>t_1$:
\begin{equation}\label{functional-bounds}
\begin{aligned}
&\frac12\bigl(\|u_t\|_{L^2(0,\pi)}^2+\|u_x\|_{L^2(0,\pi)}^2+c\|\tau-\overline{\tau}\|_{L^2(0,\pi)}^2\bigr)\leq\mathcal F\\
&\quad\leq\frac12\bigl(\|u_t\|_{L^2(0,\pi)}^2+\|u_x\|_{L^2(0,\pi)}^2+C\|\tau-\overline{\tau}\|_{L^2(0,\pi)}^2\bigr)
\end{aligned}
\end{equation}
and
\begin{equation}\label{temperature-deviation}
\|\theta-e^{\overline{\tau}}\|_{L^2(0,\pi)}\leq C\|\tau-\overline{\tau}\|_{L^2(0,\pi)}.
\end{equation}
\end{lemma}

\begin{proof}
Since $\int_0^\pi (\tau-\overline{\tau})\,\mathrm{d}x=0$ and $\theta=e^\tau$, we have
\[
\int_0^\pi\theta\,\mathrm{d}x-\pi e^{\overline{\tau}}
=\int_0^\pi e^{\overline{\tau}}\bigl(e^{\tau-\overline{\tau}}-1-(\tau-\overline{\tau})\bigr)\,\mathrm{d}x.
\]
For $f\in C^2(\mathbb{R})$ and $a,b\in\mathbb{R}$, Taylor's formula with integral remainder (see \cite[Theorem~8.29]{Protter}) reads
\[
f(b)=f(a)+f'(a)(b-a)+(b-a)^2\int_0^1(1-s)f''\bigl(a+s(b-a)\bigr)\,\mathrm{d}s.
\]
Applying this formula to the exponential function with $a=\overline{\tau}$ and $b=\tau$ gives
\[
e^{\overline{\tau}}(e^{\tau-\overline{\tau}}-1-(\tau-\overline{\tau}))=(\tau-\overline{\tau})^2\int_0^1(1-s)e^{(1-s)\overline{\tau}+s\tau}\,\mathrm{d}s.
\]
Since both $e^{\overline{\tau}}$ and $\theta$ lie in $[c,C]$, we have
$e^{(1-s)\overline{\tau}+s\tau}=e^{(1-s)\overline{\tau}}\theta^s\in[c,C]$ for every $s\in[0,1]$.
Using these bounds for $e^{(1-s)\overline{\tau}+s\tau}$ in Taylor's formula above and noting that $\int_0^1(1-s)\,\mathrm{d}s=1/2$, we obtain
\[
\frac{c}{2}(\tau-\overline{\tau})^2\leq e^{\overline{\tau}}(e^{\tau-\overline{\tau}}-1-(\tau-\overline{\tau}))\leq\frac{C}{2}(\tau-\overline{\tau})^2
\qquad\text{for a.e. }(x,t)\in(0,\pi)\times(t_1,\infty).
\]
This yields \eqref{functional-bounds} upon integration over $(0,\pi)$ and addition of the mechanical energy.

Let us now prove the second inequality.
Since $\theta=e^\tau$, the fundamental theorem of calculus applied to $s\mapsto e^{(1-s)\overline{\tau}+s\tau}$ gives
\[
\theta-e^{\overline{\tau}}=(\tau-\overline{\tau})\int_0^1e^{(1-s)\overline{\tau}+s\tau}\,\mathrm{d}s.
\]
As $0<e^{(1-s)\overline{\tau}+s\tau}=e^{(1-s)\overline{\tau}}\theta^s\leq C$ for $0\leq s\leq1$, we obtain
$|\theta-e^{\overline{\tau}}|\leq C|\tau-\overline{\tau}|$ almost everywhere on $(0,\pi)\times(t_1,\infty)$.
Taking the $L^2(0,\pi)$ norm in space yields \eqref{temperature-deviation} for almost every $t>t_1$.
\end{proof}

Let us introduce
\[
I_1(t)\mathrel{:=}\int_0^\pi u(x,t)u_t(x,t)\,\mathrm{d}x,\qquad
I_2(t)\mathrel{:=}\int_0^\pi \bigl(\tau(x,t)-\overline{\tau}(t)\bigr)z(x,t)\,\mathrm{d}x.
\]
For $\beta>0$, we combine these two integrals with $\mathcal{F}$ to define
\[
\mathcal{L}(t)\mathrel{:=}\mathcal{F}(t)+\frac{\beta\mu}{4}I_1(t)-\beta I_2(t).
\]
The constant $\beta$ will be chosen below.

To compute the time derivative of $\mathcal{L}$, we need the derivatives of $I_1$ and $I_2$. The following lemma provides formulas for both.

\begin{lemma}
Let $(u,\theta)$ be a weak solution as in Theorem~\ref{main}. Then $I_1$ and $I_2$ are locally absolutely continuous on $(0,\infty)$, and the following identities hold for almost every $t>0$:
\begin{align}
I_1'(t)
&=\|u_t\|_{L^2(0,\pi)}^2-\|u_x\|_{L^2(0,\pi)}^2
-\mu\int_0^\pi \theta u_x\,\mathrm{d}x,\label{I1-derivative}\\
I_2'(t)
&=\mu\|u_t\|_{L^2(0,\pi)}^2+\int_0^\pi \tau_x u_t\,\mathrm{d}x
+\int_0^\pi |\tau_x|^2 z\,\mathrm{d}x\notag\\
&\quad-\int_0^\pi(\tau-\overline{\tau})u_x\,\mathrm{d}x
-\mu\int_0^\pi(\tau-\overline{\tau})(\theta-\overline{\theta})\,\mathrm{d}x.\label{I2-derivative}
\end{align}
\end{lemma}

\begin{proof}
We begin with the first identity, using the notation from the proof of Lemma~\ref{timecontinuity}.
Let $(\eta_n)_{n\geq1}$ be the orthonormal sine basis of $L^2(0,\pi)$, given by $\eta_n(x)\mathrel{:=}\sqrt{2/\pi}\sin(nx)$.
We use the Fourier coefficients
\[
u_n\mathrel{:=}(u,\eta_n)_{L^2(0,\pi)},\qquad F_n\mathrel{:=}(\mu\theta_x,\eta_n)_{L^2(0,\pi)}.
\]
By \eqref{variational-wave}, these coefficients satisfy
\[
u_n''+n^2u_n=F_n.
\]
Fix $0<a<b<\infty$. Set
\[
I_{1,N}(t)\mathrel{:=}\sum_{n=1}^N u_n(t)u_n'(t),\qquad N\in\mathbb{N}.
\]
Since $u_n\in H^2(a,b)$, the product rule and the modal equation give
\[
I_{1,N}'(t)
=\sum_{n=1}^N\bigl(|u_n'|^2-n^2|u_n|^2+u_nF_n\bigr)
\qquad\text{for a.e. }t\in(a,b).
\]
For $t\in(a,b)$, integrating this equality over $[a,t]$ gives
\[
I_{1,N}(t)-I_{1,N}(a)
=\int_a^t\sum_{n=1}^N\bigl(|u_n'(s)|^2-n^2|u_n(s)|^2+u_n(s)F_n(s)\bigr)\,\mathrm{d}s.
\]
We now pass to the limit as $N\to\infty$. By Parseval's identity, $I_{1,N}(s)\to I_1(s)$ for every $s\in[a,b]$, so the left-hand side converges to $I_1(t)-I_1(a)$.

On the right-hand side, the sums of squares converge to $\|u_t\|_{L^2(0,\pi)}^2$ and $\|u_x\|_{L^2(0,\pi)}^2$, respectively, and are bounded by these quantities. By the Cauchy--Schwarz inequality and Parseval's identity,
\[
\left|\sum_{n=1}^N u_nF_n\right|
\leq \mu\|u\|_{L^2(0,\pi)}\|\theta_x\|_{L^2(0,\pi)}.
\]
The mixed sum converges to $\mu\int_0^\pi u\theta_x\,\mathrm{d}x$ for almost every time. All three bounds are integrable on $[a,b]$, so the dominated convergence theorem gives
\[
I_1(t)-I_1(a)
=\int_a^t\left(
\|u_t(\cdot,s)\|_{L^2(0,\pi)}^2-\|u_x(\cdot,s)\|_{L^2(0,\pi)}^2
+\mu\int_0^\pi u(x,s)\theta_x(x,s)\,\mathrm{d}x
\right)\mathrm{d}s.
\]
This shows that $I_1$ is locally absolutely continuous on $(0,\infty)$. Differentiating in time and integrating by parts in space yields \eqref{I1-derivative}.

We now turn to the second identity. Since $z=P(u_t)$ has zero spatial mean, we have
\[
I_2(t)=\int_0^\pi \tau(x,t)z(x,t)\,\mathrm{d}x.
\]
We use the Steklov averages introduced in the proof of Lemma~\ref{entropy-chain-rule}. Recall that
\[
(S_h f)(t)\mathrel{:=}\frac{1}{h}\int_t^{t+h}f(s)\,\mathrm{d}s,\qquad h>0.
\]
Since $z\in C((0,\infty);H^1(0,\pi))$, we have $S_hz\to z$ uniformly on $(a,b)$ in the $H^1(0,\pi)$ norm as $h\to0^+$.
By Lemma~\ref{timecontinuity} and \eqref{z-derivatives}, $z_t$ has a representative in $C((0,\infty);L^2(0,\pi))$.
It follows that
\[
\partial_t(S_hz)=S_h(z_t)\longrightarrow z_t
\qquad\text{in }C([a,b];L^2(0,\pi))\text{ as }h\to0^+.
\]
Let us test \eqref{log-temperature} with $\chi S_hz$, where $\chi\in C_c^\infty(a,b)$, and integrate over $(a,b)$.
We obtain
\[
\begin{aligned}
\int_a^b \chi(t)\langle\tau_t,S_hz\rangle_{(H^1)^*}\,\mathrm{d}t
&=-\int_a^b \chi'(t)(\tau,S_hz)_{L^2(0,\pi)}\,\mathrm{d}t\\
&\quad-\int_a^b \chi(t)(\tau,\partial_t(S_hz))_{L^2(0,\pi)}\,\mathrm{d}t.
\end{aligned}
\]
Since $S_hz\to z$ uniformly in $H^1(0,\pi)$ and $\tau_t\in L^1(a,b;(H^1(0,\pi))^*)$, we can pass to the limit in the duality pairing. In the two terms on the right, we use the uniform convergence of $S_hz$ and $\partial_t(S_hz)$ in $L^2(0,\pi)$ and the boundedness of $\tau$ in $L^\infty(a,b;L^2(0,\pi))$. Thus
\[
-\int_a^b\chi'(t)I_2(t)\,\mathrm{d}t
=\int_a^b\chi(t)\bigl[\langle\tau_t,z\rangle_{(H^1)^*}
+(\tau,z_t)_{L^2(0,\pi)}\bigr]\,\mathrm{d}t.
\]
The expression in brackets belongs to $L^1(a,b)$. Since $I_2$ is continuous, it is therefore absolutely continuous on $[a,b]$, with
\[
I_2'(t)=\langle\tau_t,z\rangle_{(H^1)^*}+(\tau,z_t)_{L^2(0,\pi)}
\qquad\text{for a.e. }t\in(a,b).
\]
Using \eqref{log-temperature}, the definition of $D_N$, and $z_x=-u_t$ from \eqref{z-derivatives}, we obtain
\[
\begin{aligned}
\langle\tau_t,z\rangle_{(H^1)^*}
&=-\int_0^\pi(\tau_x+\mu u_t)z_x\,\mathrm{d}x
+\int_0^\pi|\tau_x|^2z\,\mathrm{d}x\\
&=\int_0^\pi\tau_xu_t\,\mathrm{d}x
+\mu\|u_t\|_{L^2(0,\pi)}^2
+\int_0^\pi|\tau_x|^2z\,\mathrm{d}x.
\end{aligned}
\]
Since $z$ has zero spatial mean for every $t$, its time derivative has zero spatial mean for almost every $t$. Hence \eqref{z-derivatives} gives
\[
\begin{aligned}
(\tau,z_t)_{L^2(0,\pi)}
&=(\tau-\overline{\tau},z_t)_{L^2(0,\pi)}\\
&=-\int_0^\pi(\tau-\overline{\tau})u_x\,\mathrm{d}x
-\mu\int_0^\pi(\tau-\overline{\tau})(\theta-\overline{\theta})\,\mathrm{d}x.
\end{aligned}
\]
Adding these two expressions gives the second identity. Since $[a,b]\subset(0,\infty)$ was arbitrary, $I_2$ is locally absolutely continuous on $(0,\infty)$.
\end{proof}

We now prove the exponential decay estimate \eqref{decay}. We choose $\beta$ so that $\mathcal L$ is comparable to $\mathcal F$ and the derivative identities \eqref{I1-derivative} and \eqref{I2-derivative} yield a differential inequality for $\mathcal L$. The bounds on $\mathcal F$ then give the decay of the mechanical energy and the temperature deviation from $E_0/\pi$.

\begin{proof}[Proof of Theorem~\ref{main}]
Lemma~\ref{timecontinuity} gives \eqref{continuity}. Fix $t_1>0$ and choose $0<c<C$ as in \eqref{bounds} on $(t_1,\infty)$. Since $\log$ is Lipschitz on $[c,C]$, the continuity of $\theta$ in $L^2(0,\pi)$ gives a representative of $\tau$ in $C([t_1,\infty);L^2(0,\pi))$.

Testing \eqref{log-temperature} with the constant function $1$ gives
\[
\frac{\mathrm{d}}{\mathrm{d}t}\overline{\tau}
=\frac1\pi\|\tau_x\|_{L^2(0,\pi)}^2.
\]
The right-hand side is locally integrable in time since $\tau_x=\theta_x/\theta$. Thus $\overline{\tau}$ is locally absolutely continuous, and
\[
\mathcal F'=-e^{\overline{\tau}}\|\tau_x\|_{L^2(0,\pi)}^2
\leq-c\|\tau_x\|_{L^2(0,\pi)}^2
\qquad\text{for a.e. }t>t_1.
\]

The Poincar\'e inequality on $(0,\pi)$ for functions with zero trace or zero mean holds with constant $1$. Using this inequality, the bound $\|P(u_t)\|_{L^2(0,\pi)}\leq\|u_t\|_{L^2(0,\pi)}$, and \eqref{functional-bounds}, we obtain
\[
|I_1|\leq\mathcal F,\qquad |I_2|\leq c^{-1/2}\mathcal F.
\]
Consequently, if
\begin{equation}\label{beta-equivalence-condition}
\beta\left(\frac{\mu}{4}+c^{-1/2}\right)\leq\frac12,
\end{equation}
then
\begin{equation}\label{lyapunov-equivalence}
\tfrac12\mathcal F\leq\mathcal L\leq\tfrac32\mathcal F.
\end{equation}

For the derivative estimate, note that $\int_0^\pi u_x\,\mathrm{d}x=0$, so in \eqref{I1-derivative} we can replace $\theta$ by $\theta-e^{\overline{\tau}}$. Subtracting the spatial mean is an orthogonal projection in $L^2(0,\pi)$. Combining this fact with \eqref{temperature-deviation} and the Poincar\'e inequality gives
\[
\|\theta-\overline{\theta}\|_{L^2(0,\pi)}
\leq\|\theta-e^{\overline{\tau}}\|_{L^2(0,\pi)}
\leq C\|\tau-\overline{\tau}\|_{L^2(0,\pi)}
\leq C\|\tau_x\|_{L^2(0,\pi)}.
\]
The same argument without the projection bounds $\|\theta-e^{\overline{\tau}}\|_{L^2(0,\pi)}$ by $C\|\tau_x\|_{L^2(0,\pi)}$. Set $M\mathrel{:=}C_P\|u_t\|_{L^\infty(t_1,\infty;L^2(0,\pi))}$ and $K\mathrel{:=}1+\mu^2 C/4$. Then $\|z\|_{L^\infty(0,\pi)}\leq M$ for almost every $t>t_1$. By \eqref{I1-derivative} and \eqref{I2-derivative}, we obtain
\[
\begin{aligned}
\mathcal L'
&\leq -c\|\tau_x\|_{L^2(0,\pi)}^2
-\frac{3\beta\mu}{4}\|u_t\|_{L^2(0,\pi)}^2
-\frac{\beta\mu}{4}\|u_x\|_{L^2(0,\pi)}^2\\
&\quad+\beta\|\tau_x\|_{L^2(0,\pi)}\|u_t\|_{L^2(0,\pi)}
+\beta K\|\tau_x\|_{L^2(0,\pi)}\|u_x\|_{L^2(0,\pi)}
+\beta(M+\mu C)\|\tau_x\|_{L^2(0,\pi)}^2.
\end{aligned}
\]
Young's inequality bounds the first mixed term by $\beta\mu\|u_t\|_{L^2(0,\pi)}^2/4+\beta\|\tau_x\|_{L^2(0,\pi)}^2/\mu$ and the second by $\beta\mu\|u_x\|_{L^2(0,\pi)}^2/8+2\beta K^2\|\tau_x\|_{L^2(0,\pi)}^2/\mu$. Choose $\beta>0$ to satisfy \eqref{beta-equivalence-condition} and
\[
\beta\left(M+\mu C+\frac1\mu+\frac{2K^2}{\mu}\right)\leq\frac c2.
\]
It follows that
\[
\mathcal L'\leq
-\frac{\beta\mu}{2}\|u_t\|_{L^2(0,\pi)}^2
-\frac{\beta\mu}{8}\|u_x\|_{L^2(0,\pi)}^2
-\frac c2\|\tau_x\|_{L^2(0,\pi)}^2.
\]
By \eqref{functional-bounds}, \eqref{lyapunov-equivalence}, and the Poincar\'e inequality for $\tau-\overline{\tau}$, this implies $\mathcal L'\leq-\gamma_{t_1}\mathcal L$ for some $\gamma_{t_1}>0$. Since $\mathcal L$ is locally absolutely continuous, integration gives, for every $t\geq t_1$,
\[
\mathcal F(t)\leq 2\mathcal L(t)\leq 3\mathcal F(t_1)e^{-\gamma_{t_1}(t-t_1)}.
\]

Finally, $E_0/\pi-e^{\overline{\tau}}=\mathcal F/\pi$ and $0\leq\mathcal F\leq E_0$. Thus \eqref{temperature-deviation} gives
\[
\Bigl\|\theta-\frac{E_0}{\pi}\Bigr\|_{L^2(0,\pi)}^2
\leq 2C^2\|\tau-\overline{\tau}\|_{L^2(0,\pi)}^2
+\frac{2E_0}{\pi}\mathcal F.
\]
The lower bound in \eqref{functional-bounds} now controls the left-hand side of \eqref{decay} by a constant times $\mathcal F$. Since $t_1>0$ was arbitrary, this proves \eqref{decay}.
\end{proof}

\part{Unbounded number of spatial sign changes}\label{part-oscillations}

This part is devoted to proving Theorem~\ref{signchanges}.

\section[Technical lemmas]{Technical lemmas}\label{technical-lemmas}

In this section we prove two technical lemmas needed for the proof of Theorem~\ref{signchanges}. First, we study the cosine moments of a function $g$ analytic near $[0,\pi]$ and show that, when $g$ has few sign changes, its first moments control the others.

For $g\in L^1(0,\pi)$, we define its cosine moments by
\begin{equation}\label{cosine-moments}
I_k(g):=\frac{1}{\pi}\int_0^\pi g(x)\cos(kx)\,\mathrm{d}x,
\qquad k=0,1,2,\ldots.
\end{equation}
For $k\geq1$, the coefficient of $\cos(kx)$ in the cosine expansion of $g$ is $2I_k(g)$.

\begin{lemma}\label{moment-bound-signchanges}
Let $K,n\geq0$ be integers. There exists a constant $C=C(K,n)>0$ such that every function $g$ that is analytic in a neighborhood of $[0,\pi]$ and satisfies $\mathfrak{z}(g)\leq K$ obeys
\[
|I_n(g)|\leq C\max_{0\leq k\leq K}|I_k(g)|.
\]
\end{lemma}

\noindent\textit{Proof.}
The assertion is immediate if $g\equiv0$. Henceforth, assume that $g\not\equiv0$. Since $g$ is analytic in a neighborhood of the compact interval $[0,\pi]$, it has only finitely many zeros in $[0,\pi]$.
Let $x_1<\cdots<x_d$ be the zeros in $(0,\pi)$ at which $g$ changes sign. Then $d=\mathfrak{z}(g)\leq K$; we allow $d=0$ if $g$ has no sign changes.
Set $y_i\mathrel{:=}\cos x_i$ for $i=1,\ldots,d$, and define
\[
P(y):=\prod_{i=1}^d(y-y_i).
\]
When $d=0$, we set $P\equiv1$.
Since $x\mapsto\cos x$ is strictly decreasing on $[0,\pi]$, the function $P(\cos x)$ changes sign precisely at $x_1,\ldots,x_d$.
Consequently, $g(x)P(\cos x)$ is either nonnegative or nonpositive throughout $[0,\pi]$, and hence
\[
\int_0^\pi |g(x)P(\cos x)|\,\mathrm{d}x
=\left|\int_0^\pi g(x)P(\cos x)\,\mathrm{d}x\right|.
\]

For $j=0,1,2,\ldots$, let $T_j$ denote the Chebyshev polynomial defined by $T_j(\cos x)\mathrel{:=}\cos(jx)$.
Equivalently, these polynomials satisfy $T_0(y)=1$, $T_1(y)=y$, and
\[
T_{j+1}(y)=2yT_j(y)-T_{j-1}(y),\qquad j\geq1.
\]
Thus $T_0,\ldots,T_K$ form a basis of the polynomials of degree at most $K$.
Divide $T_n$ by $P$ to write
\[
T_n=PQ+S,\qquad \deg S<d.
\]
For $d=0$, we take $S\mathrel{:=}0$.
There exists a constant $C$, depending only on $K$ and $n$, such that the absolute values of all coefficients of $P$, $Q$, and $S$ are bounded by $C$.

\begingroup
Let $p_{{l}}$ be the coefficient of $y^{d-{l}}$ in $P$. The product defining $P$ gives $p_0=1$ and
\[
p_{{l}}=(-1)^{{l}}\sum_{1\leq i_1<\cdots<i_{{l}}\leq d}y_{i_1}\cdots y_{i_{{l}}},
\qquad 1\leq{l}\leq d.
\]
Each product has absolute value at most $1$ because $|y_i|\leq1$. Hence
$|p_{{l}}|\leq\binom{d}{{l}}\leq 2^d\leq 2^K$ for $0\leq{l}\leq d$.

\begingroup
Let $M_n$ be the largest absolute value of a coefficient of $T_n$. Since $P$ is monic and its coefficients are bounded in absolute value by $2^K$, each step of polynomial division increases the coefficient bound by at most a factor of $1+2^K$. There are at most $n+1$ steps, so every coefficient of $Q$ and $S$ is bounded in absolute value by $M_n(1+2^K)^{n+1}$. Thus we may take
\[
C:=\max\{2^K,M_n(1+2^K)^{n+1}\}.
\]
\par\endgroup
\par\endgroup

We see that the degrees of $P$ and $S$ do not exceed $K$.
Hence we can expand them in the basis $T_0,\ldots,T_K$ as
\[
P=\sum_{k=0}^K w_kT_k,\qquad
S=\sum_{k=0}^K u_kT_k.
\]
Increasing $C$ if necessary, we have $|w_k|,|u_k|\leq C$ for $0\leq k\leq K$.
The constant $C$ still depends only on $K$ and $n$.

Using the expansion of $P$, we obtain
\begingroup
\begin{equation}\label{moment-P-bound}
\begin{aligned}
&\left|\int_0^\pi g(x)P(\cos x)\,\mathrm{d}x\right|
=\left|\sum_{k=0}^K w_k\int_0^\pi g(x)T_k(\cos x)\,\mathrm{d}x\right|\\
&\qquad=\pi\left|\sum_{k=0}^K w_k I_k(g)\right|
\leq \pi C\sum_{k=0}^K |I_k(g)|
\leq \pi C(K+1)\max_{0\leq k\leq K}|I_k(g)|.
\end{aligned}
\end{equation}
\endgroup
Likewise, replacing $P$ by $S$ gives
\begin{equation}\label{moment-S-bound}
\left|\int_0^\pi g(x)S(\cos x)\,\mathrm{d}x\right|
\leq \pi C(K+1)\max_{0\leq k\leq K}|I_k(g)|.
\end{equation}
Finally, using $T_n=PQ+S$, the constant sign of $gP(\cos x)$, and \eqref{moment-P-bound}--\eqref{moment-S-bound}, we obtain
\[
\begin{aligned}
|I_n(g)|
&\leq \frac{1}{\pi}\|Q\|_{L^\infty(-1,1)}
\left|\int_0^\pi g(x)P(\cos x)\,\mathrm{d}x\right|
+\frac{1}{\pi}\left|\int_0^\pi g(x)S(\cos x)\,\mathrm{d}x\right|\\
&\leq C(K+1)\bigl(\|Q\|_{L^\infty(-1,1)}+1\bigr)
\max_{0\leq k\leq K}|I_k(g)|.
\end{aligned}
\]
The coefficient bound above and $\deg Q\leq n$ imply $\|Q\|_{L^\infty(-1,1)}\leq C(n+1)$. This completes the proof.
\hfill$\square$

\begingroup
Each cosine has infinitely many zeros on $[0,\infty)$. By choosing the phase of the second cosine, we can ensure that the two cosines are never simultaneously too small.

\begin{lemma}[Choice of phase]\label{phase-choice}
Let $\omega,\nu>0$. There exist $\psi\in[0,2\pi)$ and $d>0$ such that
\[
\max\bigl\{|\cos(\omega t)|,|\cos(\nu t+\psi)|\bigr\}
\geq d(1+t)^{-2}\qquad\text{for every }t\geq0.
\]
\end{lemma}

\begin{proof}
The positive zeros of $\cos(\omega t)$ are $s_k=(2k-1)\pi/(2\omega)$, $k\geq1$.
For each $k\geq1$, let
\[
\Psi_k:=\bigl\{\psi\in[0,2\pi):|\cos(\nu s_k+\psi)|<(k+1)^{-2}\bigr\}.
\]
Over one full period, the length of this set is independent of the shift $\nu s_k$. Since $\arcsin r\leq\pi r/2$ for $0\leq r\leq1$, we have
\[
|\Psi_k|=4\arcsin\bigl((k+1)^{-2}\bigr)\leq\frac{2\pi}{(k+1)^2}.
\]
Hence
\[
\left|\bigcup_{k\geq1}\Psi_k\right|
\leq 2\pi\sum_{k=1}^\infty\frac{1}{(k+1)^2}
<2\pi\sum_{k=1}^\infty\frac{1}{k(k+1)}=2\pi.
\]
We may therefore choose $\psi\in[0,2\pi)\setminus\bigcup_{k\geq1}\Psi_k$. Then
\begin{equation}\label{phase-zeros-bound}
|\cos(\nu s_k+\psi)|\geq(k+1)^{-2}\qquad\text{for every }k\geq1.
\end{equation}

Fix $t\geq0$ and choose a nearest positive zero $s_k$. Then $\omega|t-s_k|\leq\pi/2$, so the concavity of $\sin$ on $[0,\pi/2]$ gives
\[
|\cos(\omega t)|=\sin(\omega|t-s_k|)\geq\frac{2\omega}{\pi}|t-s_k|.
\]
Since the second cosine is $\nu$-Lipschitz, we obtain
\begin{equation}\label{phase-cosine-comparison}
\begin{aligned}
|\cos(\nu s_k+\psi)|
&\leq |\cos(\nu t+\psi)|+\nu|t-s_k|\\
&\leq\left(1+\frac{\pi\nu}{2\omega}\right)
\max\bigl\{|\cos(\omega t)|,|\cos(\nu t+\psi)|\bigr\}.
\end{aligned}
\end{equation}
Moreover, $s_k\leq t+\pi/(2\omega)$ implies
\begin{equation}\label{phase-index-time}
k+1\leq 2+\frac{\omega t}{\pi}\leq C(1+t),
\end{equation}
where $C>0$ depends only on $\omega$. Combining \eqref{phase-zeros-bound}, \eqref{phase-cosine-comparison}, and \eqref{phase-index-time} proves the assertion with $d=C^{-2}(1+\pi\nu/(2\omega))^{-1}$.
\end{proof}
\par\endgroup

\section[Analytic Gevrey--Sobolev spaces]{Analytic Gevrey--Sobolev spaces}\label{analytic-fourier-spaces}

\begingroup
Let $\mathbb T\mathrel{:=}\mathbb R/(2\pi\mathbb Z)$. For $s\geq0$ and $f\in L^2(\mathbb T)$, set
\begin{equation}\label{analytic-fourier-norm}
\|f\|_{1,s}^2
\mathrel{:=}\sum_{k\in\mathbb Z}e^{2|k|}\langle k\rangle^{2s}|\widehat f(k)|^2,
\quad \langle k\rangle\mathrel{:=}(1+k^2)^{1/2},\quad
\widehat f(k)\mathrel{:=}\frac1{2\pi}\int_{-\pi}^{\pi}f(x)e^{-ikx}\,\mathrm{d}x.
\end{equation}
We define $H^s_1(\mathbb T)\mathrel{:=}\{f\in L^2(\mathbb T):\|f\|_{1,s}<\infty\}$ and equip it with the norm $\|\cdot\|_{1,s}$.
These are analytic Gevrey--Sobolev spaces of Gevrey order $1$, as in \cite[(1.3)]{GuoTiti} in one space dimension with $p=s$ and $\tau=1$. {In the proof of Lemma~\ref{nonlinear-profile}, we will construct solutions of \eqref{system} taking values in $H^s_1(\mathbb T)$ for suitable values of $s$. This will allow us to establish the required regularity of these solutions.}

{In the following lemma, we show that functions in $H^s_1(\mathbb T)$ extend holomorphically to the strip $|\operatorname{Im}z|<1$.}

\begin{lemma}[Holomorphic extension]\label{analytic-extension}
Let $s\geq0$ and $f\in H^s_1(\mathbb T)$. {For every integer $r\geq0$, we have}
\begingroup
\begin{equation}\label{analytic-embedding-profile}
\sum_{k\in\mathbb Z}|k|^r|\widehat f(k)|
\leq\left(\sum_{k\in\mathbb Z}|k|^{2r}
e^{-2|k|}\langle k\rangle^{-2s}\right)^{1/2}
\|f\|_{1,s}.
\end{equation}
\endgroup
Moreover, $f$ has a representative that extends holomorphically to $|\operatorname{Im}z|<1$.
\end{lemma}

\begin{proof}
{Fix $0\leq\rho<1$.} For each $k\in\mathbb Z$, write
\[
|k|^r e^{\rho|k|}|\widehat f(k)|
=\bigl(e^{|k|}\langle k\rangle^s|\widehat f(k)|\bigr)
 \bigl(|k|^r e^{-(1-\rho)|k|}\langle k\rangle^{-s}\bigr).
\]
The Cauchy--Schwarz inequality and \eqref{analytic-fourier-norm} give
\[
{\sum_{k\in\mathbb Z}|k|^r e^{\rho|k|}|\widehat f(k)|
\leq\left(\sum_{k\in\mathbb Z}|k|^{2r}
e^{-2(1-\rho)|k|}\langle k\rangle^{-2s}\right)^{1/2}
\|f\|_{1,s}.}
\]
{Taking $\rho=0$ in this inequality gives \eqref{analytic-embedding-profile}.} The sum on the right is finite because $1-\rho>0$.

{To obtain the holomorphic extension, take $r=0$ in the inequality above.} For $|\operatorname{Im}z|\leq\rho$ we have $|\widehat f(k)e^{ikz}|\leq e^{\rho|k|}|\widehat f(k)|$. By the Weierstrass $M$-test, the Fourier series
\[
F(z)\mathrel{:=}\sum_{k\in\mathbb Z}\widehat f(k)e^{ikz}
\]
converges absolutely and uniformly on each such closed strip. For $N=0,1,2,\ldots$, set $F_N(z)\mathrel{:=}\sum_{|k|\leq N}\widehat f(k)e^{ikz}$. The function $F_N$ is holomorphic on $\mathbb C$ for every $N$.
We see that $F_N$ converges locally uniformly to $F$ on the open strip $|\operatorname{Im}z|<1$.
By the theorem on locally uniform limits of holomorphic functions, $F$ is holomorphic on $|\operatorname{Im}z|<1$. On the real axis, $F_N$ converges to $f$ in $L^2(\mathbb T)$, so $F$ agrees with $f$ almost everywhere there.
\end{proof}
\par\endgroup

\begingroup
{The following lemma shows that $H^s_1(\mathbb T)$ is an algebra for $s>1/2$.}

\begin{lemma}[Algebra property]\label{analytic-algebra}
For every $s>1/2$, the space $H^s_1(\mathbb T)$ is an algebra. Moreover, there exists a constant $C_s>0$, depending only on $s$, such that
\begin{equation}\label{analytic-algebra-profile}
\|fg\|_{1,s}\leq C_s\|f\|_{1,s}\|g\|_{1,s}
\end{equation}
for all $f,g\in H^s_1(\mathbb T)$.
\end{lemma}

\begin{proof}
Fix $s>1/2$ and $f,g\in H^s_1(\mathbb T)$. {Estimate~\eqref{analytic-embedding-profile} with $r=0$ gives}
\[
\sum_{k\in\mathbb Z}|\widehat f(k)|<\infty,
\qquad \sum_{k\in\mathbb Z}|\widehat g(k)|<\infty.
\]
Thus the Fourier series converge absolutely and uniformly to continuous representatives of $f$ and $g$. Their product is an absolutely and uniformly convergent double series, since
\[
\sum_{{l},m\in\mathbb Z}|\widehat f({l})\widehat g(m)|
=\left(\sum_{{l}\in\mathbb Z}|\widehat f({l})|\right)
\left(\sum_{m\in\mathbb Z}|\widehat g(m)|\right)<\infty.
\]
We may therefore multiply the series and integrate term by term to obtain
\[
\widehat{fg}(k)=\sum_{{l}\in\mathbb Z}\widehat f({l})\widehat g(k-{l}),
\qquad k\in\mathbb Z.
\]

Define the nonnegative sequences
\[
\begin{aligned}
a_k&:=e^{|k|}|\widehat f(k)|,
& b_k&:=e^{|k|}|\widehat g(k)|,\\
A_k&:=\langle k\rangle^s a_k,
& B_k&:=\langle k\rangle^s b_k.
\end{aligned}
\]
Then $\|A\|_{\ell^2}=\|f\|_{1,s}$ and $\|B\|_{\ell^2}=\|g\|_{1,s}$. Set
\[
d_s:=\left(\sum_{k\in\mathbb Z}\langle k\rangle^{-2s}\right)^{1/2}<\infty,
\]
where finiteness follows from $2s>1$. The Cauchy--Schwarz inequality gives
\[
\begin{aligned}
\|a\|_{\ell^1}
&=\sum_{k\in\mathbb Z}\langle k\rangle^{-s}A_k
\leq d_s\|A\|_{\ell^2}=d_s\|f\|_{1,s},\\
\|b\|_{\ell^1}
&\leq d_s\|B\|_{\ell^2}=d_s\|g\|_{1,s}.
\end{aligned}
\]

For $r,t\geq0$, we have $(r+t)^s\leq c_s(r^s+t^s)$ with $c_s:=2^{\max\{s-1,0\}}$. Since
\[
\langle k\rangle\leq\langle{l}\rangle+\langle k-{l}\rangle,
\qquad e^{|k|}\leq e^{|{l}|}e^{|k-{l}|},
\]
the convolution formula yields
\begingroup
\[
e^{|k|}\langle k\rangle^s|\widehat{fg}(k)|
\leq c_s\sum_{l\in\mathbb Z}
\bigl(\langle l\rangle^s+\langle k-l\rangle^s\bigr)a_l b_{k-l}
=c_s\bigl((A*b)_k+(a*B)_k\bigr),
\]
\endgroup
where $(p*q)_k:=\sum_{{l}\in\mathbb Z}p_{{l}} q_{k-{l}}$ denotes convolution. Taking the $\ell^2$ norm and applying Young's inequality $\|p*q\|_{\ell^2}\leq\|p\|_{\ell^2}\|q\|_{\ell^1}$, also with the factors interchanged, we obtain
\begingroup
\[
\begin{aligned}
\|fg\|_{1,s}
&\leq c_s\bigl(\|A*b\|_{\ell^2}+\|a*B\|_{\ell^2}\bigr)\\
&\leq c_s\bigl(\|A\|_{\ell^2}\|b\|_{\ell^1}
+\|a\|_{\ell^1}\|B\|_{\ell^2}\bigr)
\leq 2c_sd_s\|f\|_{1,s}\|g\|_{1,s}.
\end{aligned}
\]
\endgroup
The right-hand side is finite, so $fg\in H^s_1(\mathbb T)$. Taking $C_s:=2c_sd_s$ proves \eqref{analytic-algebra-profile}.
\end{proof}
\par\endgroup

\section[High-frequency spectrum of the linearized system]{High-frequency spectrum of the linearized system}\label{linearized-spectrum}

Following \cite[Section~4]{CieslakJendrejStinner}, we linearize \eqref{system} about $(u,\theta)=(0,\widetilde{\Theta})$, where $\widetilde{\Theta}>0$.
\begingroup
With $\xi\mathrel{:=}\theta-\widetilde{\Theta}$, omitting the quadratic term $\mu\xi u_{tx}$ gives
\begin{equation}\label{linearized-system}
\begin{cases}
u_{tt}-u_{xx}=\mu\xi_x,&x\in(0,\pi),\ t>0,\\
\xi_t-\xi_{xx}=\mu\widetilde{\Theta}\,u_{tx},&x\in(0,\pi),\ t>0,\\
u=0,\quad \xi_x=0,&x\in\{0,\pi\},\ t>0.
\end{cases}
\end{equation}
\par\endgroup

For a mode $u(t,x)=A_n(t)\sin(nx)$ and $\xi(t,x)=b_n(t)\cos(nx)$ with $n\in\mathbb N$, the vector $z_n\mathrel{:=}(nA_n,A_n',b_n)^{\mathsf T}$ satisfies $z_n'=B_nz_n$, with
\[
B_n\mathrel{:=}\begin{pmatrix}
0&n&0\\
-n&0&-\mu n\\
0&\mu\widetilde{\Theta}n&-n^2
\end{pmatrix}.
\]

\begin{lemma}[High-frequency spectrum; {\cite[Lemmas~4.3 and~4.4]{CieslakJendrejStinner}}]\label{high-frequency-spectrum}
Let $\mu>0$ and $\widetilde{\Theta}>0$. For sufficiently large integers $n$, the matrix $B_n$ has three simple eigenvalues: a real eigenvalue $\lambda_n$ and a conjugate pair $\lambda_{\pm,n}$. They satisfy
\[
\lambda_n=-n^2+\mu^2\widetilde{\Theta}+O(n^{-2}),\qquad
\lambda_{\pm,n}=-\frac{\mu^2\widetilde{\Theta}}{2}+O(n^{-2})
\pm i\bigl(n+O(n^{-1})\bigr).
\]
\begingroup
Let $\Pi_n$, $\Pi_{+,n}$, and $\Pi_{-,n}$ be the spectral projections corresponding to $\lambda_n$, $\lambda_{+,n}$, and $\lambda_{-,n}$, respectively. Each projects onto its eigenspace along the sum of the other two eigenspaces. There is a constant $C>0$, depending only on $\mu$ and $\widetilde{\Theta}$, such that for sufficiently large $n$,
\[
\max\bigl\{\|\Pi_n\|_{2\to2},\|\Pi_{+,n}\|_{2\to2},\|\Pi_{-,n}\|_{2\to2}\bigr\}\leq C,
\qquad
\|A\|_{2\to2}\mathrel{:=}\sup_{\substack{z\in\mathbb C^3\\|z|=1}}|Az|.
\]
\par\endgroup
\end{lemma}

\begin{proof}
The matrix $B_n^{\mathsf T}$ is the matrix $A_{n,a}^*$ in \cite[(4.9)]{CieslakJendrejStinner} with $a=\widetilde{\Theta}$. Its eigenvalues are those of $B_n$. Their simplicity and the stated asymptotics follow from \cite[Lemma~4.3 and (4.11)]{CieslakJendrejStinner}; in particular, (4.11) gives the $O(n^{-2})$ error in the real parts of the conjugate pair. By \cite[Lemma~4.4]{CieslakJendrejStinner}, eigenvectors of $B_n^{\mathsf T}$ can be chosen to converge to three linearly independent vectors. Their eigenvector matrices and inverses are therefore uniformly bounded for large $n$, as are the corresponding spectral projections. The projections of $B_n$ are their transposes and have the same Euclidean operator norms.
\end{proof}

\begingroup
The following lemma refines the asymptotic formulas for the eigenvalues in Lemma~\ref{high-frequency-spectrum}.
For the conjugate eigenvalues in Lemma~\ref{high-frequency-spectrum}, write
$\lambda_{\pm,n}\mathrel{=:}-\alpha_n\pm i\beta_n$, with $\beta_n>0$. Let $p_n(\lambda)\mathrel{:=}\det(\lambda I-B_n)$.

\begin{lemma}[Refined spectral asymptotics]\label{refined-spectrum}
Let $\mu>0$ and $\widetilde{\Theta}>0$ satisfy $\mu^2\widetilde{\Theta}>1$. For sufficiently large $n$, we have
\begin{equation}\label{alpha-refinement}
\alpha_n=\frac{\mu^2\widetilde{\Theta}}2
+\frac{\mu^2\widetilde{\Theta}(\mu^2\widetilde{\Theta}-1)}{2n^2}
+O(n^{-4}),\qquad \beta_n=n+O(n^{-1}),
\end{equation}
and
\begin{equation}\label{spectral-gaps-profile}
\frac{\mu^2\widetilde{\Theta}}2<\alpha_n<\frac{3\mu^2\widetilde{\Theta}}4,\qquad
\lambda_n\leq-\frac{n^2}{2}-\mu^2\widetilde{\Theta}-1.
\end{equation}
\end{lemma}

\begin{proof}
The characteristic polynomial of $B_n$ is
\[
p_n(\lambda)=(\lambda+n^2)(\lambda^2+n^2)
+\mu^2\widetilde{\Theta}n^2\lambda.
\]
The sum of the eigenvalues equals $\operatorname{tr}B_n=-n^2$. Since $\lambda_{+,n}+\lambda_{-,n}=-2\alpha_n$, the real root is $\lambda_n=-n^2+2\alpha_n$. Put $z\mathrel{:=}n^{-2}$. For $\gamma\in\mathbb R$, direct substitution gives
\[
\frac{p_n(-n^2+2\gamma)}{2n^4}
=\gamma-\frac{\mu^2\widetilde{\Theta}}2+
\bigl((1+\mu^2\widetilde{\Theta})\gamma-4\gamma^2\bigr)z
+4\gamma^3z^2.
\]
For fixed $\mu$ and $\widetilde{\Theta}$, the right-hand side, viewed as a function of $(\gamma,z)$, does not depend on $n$.
It vanishes at $(\gamma,z)=(\mu^2\widetilde{\Theta}/2,0)$ and has derivative $1$ with respect to $\gamma$ at this point. The implicit function theorem gives a $C^2$ function ${\Lambda}$, defined near $z=0$, with ${\Lambda}(0)=\mu^2\widetilde{\Theta}/2$ and
\[
{\Lambda}(z)-\frac{\mu^2\widetilde{\Theta}}2
+\bigl((1+\mu^2\widetilde{\Theta}){\Lambda}(z)-4{\Lambda}(z)^2\bigr)z
+4{\Lambda}(z)^3z^2=0.
\]
Differentiating this identity with respect to $z$ at $z=0$ yields
\[
{\Lambda}'(0)=\frac{\mu^2\widetilde{\Theta}(\mu^2\widetilde{\Theta}-1)}2.
\]
By Lemma~\ref{high-frequency-spectrum}, $\alpha_n\to\mu^2\widetilde{\Theta}/2$. Since $p_n(-n^2+2\alpha_n)=0$, local uniqueness in the implicit function theorem gives $\alpha_n={\Lambda}(n^{-2})$ for sufficiently large $n$. Taylor's formula for ${\Lambda}$ at $z=0$ then yields the expansion of $\alpha_n$ in \eqref{alpha-refinement}. The coefficient of $n^{-2}$ in that expansion is positive, which gives the bounds on $\alpha_n$ in \eqref{spectral-gaps-profile}. The bound on $\lambda_n$ follows from $\lambda_n=-n^2+2\alpha_n$ and the boundedness of $\alpha_n$.

Expanding the characteristic polynomial, we obtain
\[
p_n(\lambda)=\lambda^3+n^2\lambda^2+(1+\mu^2\widetilde{\Theta})n^2\lambda+n^4.
\]
Vi\`ete's formulas then give
\[
\lambda_n\lambda_{+,n}\lambda_{-,n}
=(-n^2+2\alpha_n)(\alpha_n^2+\beta_n^2)=-n^4.
\]
Since $\alpha_n$ is bounded, we have
\[
\beta_n^2=\frac{n^4}{n^2-2\alpha_n}-\alpha_n^2
=n^2+\frac{2\alpha_n}{1-2\alpha_n/n^2}-\alpha_n^2
=n^2+O(1).
\]
Since $\beta_n>0$, dividing $\beta_n^2-n^2$ by $\beta_n+n\geq n$ gives
\[
\beta_n=n+O(n^{-1})>0
\qquad\text{for sufficiently large }n.
\]
\end{proof}
\par\endgroup

\begingroup
{Let $e_3:=(0,0,1)^{\mathsf T}$. In the following lemma, we estimate the projections of $e_3$ onto the eigenspaces of $B_n$. We will use these estimates to construct solutions in Lemma~\ref{nonlinear-profile}.}

\begin{lemma}[Spectral projections of the temperature forcing]
Let $\mu>0$ and $\widetilde{\Theta}>0$ satisfy $\mu^2\widetilde{\Theta}>1$. There exists a constant $C>0$, depending only on $\mu$ and $\widetilde{\Theta}$, such that the spectral projections in Lemma~\ref{high-frequency-spectrum} satisfy
\begin{equation}\label{spectral-forcing-profile}
|\Pi_{+,n}e_3|+|\Pi_{-,n}e_3|\leq Cn^{-1},
\qquad |\Pi_ne_3|\leq C
\end{equation}
for sufficiently large $n$.
\end{lemma}

\begin{proof}
By Lemma~\ref{high-frequency-spectrum}, the spectral projections are uniformly bounded.
For $z\in\mathbb C\setminus\{\lambda_n,\lambda_{+,n},\lambda_{-,n}\}$, we have
\[
(zI-B_n)^{-1}e_3
=\frac{(-\mu n^2,-\mu nz,z^2+n^2)^{\mathsf T}}{p_n(z)}.
\]
\begingroup
Direct multiplication by $zI-B_n$ verifies this identity.
For the same $z$, we also have
\[
(zI-B_n)^{-1}
=\frac{\Pi_n}{z-\lambda_n}
+\frac{\Pi_{+,n}}{z-\lambda_{+,n}}
+\frac{\Pi_{-,n}}{z-\lambda_{-,n}}.
\]
Indeed, the three distinct eigenvalues give a direct sum decomposition of $\mathbb C^3$ into their eigenspaces. Hence
\[
\Pi_n+\Pi_{+,n}+\Pi_{-,n}=I,\qquad
B_n\Pi_n=\lambda_n\Pi_n,\qquad
B_n\Pi_{\pm,n}=\lambda_{\pm,n}\Pi_{\pm,n}.
\]
Multiplying the right-hand side of the resolvent decomposition by $zI-B_n$ therefore gives $I$, which proves the formula. Its residue at each eigenvalue is the corresponding spectral projection.
\par\endgroup

\begingroup
Multiplying the resolvent decomposition by $z-\lambda_{\pm,n}$, applying it to $e_3$, and letting $z\to\lambda_{\pm,n}$, we obtain
\[
\begin{aligned}
\Pi_{\pm,n}e_3
&=\lim_{z\to\lambda_{\pm,n}}(z-\lambda_{\pm,n})(zI-B_n)^{-1}e_3\\
&=\frac{(-\mu n^2,-\mu n\lambda_{\pm,n},\lambda_{\pm,n}^2+n^2)^{\mathsf T}}
{p_n'(\lambda_{\pm,n})}.
\end{aligned}
\]
The other two spectral terms vanish in this limit because the eigenvalues are distinct. The last equality follows from the explicit resolvent formula above and
\[
\frac{p_n(z)}{z-\lambda_{\pm,n}}
=\frac{p_n(z)-p_n(\lambda_{\pm,n})}{z-\lambda_{\pm,n}}
\longrightarrow p_n'(\lambda_{\pm,n})\neq0
\qquad\text{as }z\to\lambda_{\pm,n},
\]
since $\lambda_{\pm,n}$ is a simple zero of $p_n$.
\par\endgroup

\begingroup
By Lemmas~\ref{high-frequency-spectrum} and~\ref{refined-spectrum}, we have $\alpha_n=O(1)$ and $\beta_n=n+O(n^{-1})$. Using also $\lambda_n=-n^2+2\alpha_n$, we obtain, for sufficiently large $n$,
\[
\begin{aligned}
|\lambda_{+,n}-\lambda_{-,n}|&=2\beta_n\geq n,\\
|\lambda_{\pm,n}-\lambda_n|&\geq|n^2-3\alpha_n|\geq\frac{n^2}{2}.
\end{aligned}
\]
The factorization of $p_n$ gives
\[
p_n'(\lambda_{\pm,n})
=(\lambda_{\pm,n}-\lambda_{\mp,n})
(\lambda_{\pm,n}-\lambda_n).
\]
The numerator in the formula for $\Pi_{\pm,n}e_3$ has norm $O(n^2)$, whereas $|p_n'(\lambda_{\pm,n})|\geq cn^3$. This proves the first estimate in \eqref{spectral-forcing-profile}. The second follows from the uniform bound on $\Pi_n$ in Lemma~\ref{high-frequency-spectrum} and $|e_3|=1$.
\par\endgroup
\end{proof}
\par\endgroup

\section{An analytic nonlinear solution with a prescribed oscillatory profile}\label{section-nonlinear-profile}
{The main result of this section is Lemma~\ref{nonlinear-profile} below, which constructs the solution described in Theorem~\ref{signchanges}.}
{The construction is similar to that of Cieślak, Jendrej, and Stinner~\cite[Sections~4--6]{CieslakJendrejStinner}, combining spectral estimates for the linearized system with a fixed point argument.}

\begin{lemma}[Nonlinear realization of an oscillatory profile]\label{nonlinear-profile}
Let $\mu>0$ and $\widetilde{\Theta}>0$ satisfy $\mu^2\widetilde{\Theta}>1$. There is an integer $N_0$ such that for every integer $N\geq N_0$ there are constants $\varepsilon_0,C>0$, depending only on $\mu$, $\widetilde{\Theta}$, and $N$, with the following property. For every sequence of real phases $\{\varphi_j\}\subset\mathbb R$ and every $0<\varepsilon<\varepsilon_0$, system \eqref{system} has a global classical solution $(u,\theta)$ with spatially analytic, boundary-compatible initial data and total energy $\pi\widetilde{\Theta}$. Let $\zeta_\varepsilon$ be defined by \eqref{linear-profile-definition}. For every $t\geq0$, $u(t,\cdot)$ and $\theta(t,\cdot)$ extend analytically to a fixed complex neighborhood of $[0,\pi]$, and
\begin{equation}\label{profile-remainder}
\begin{aligned}
\|\theta(t)-\widetilde{\Theta}-\zeta_\varepsilon(t)\|_{L^\infty(0,\pi)}
&\leq C\varepsilon^2{e^{-\mu^2\widetilde{\Theta}t}},\\
\|u(t)\|_{L^\infty(0,\pi)}+
\|u_t(t)\|_{L^\infty(0,\pi)}+
\|\theta(t)-\widetilde{\Theta}\|_{L^\infty(0,\pi)}
&\leq C\varepsilon {e^{-\mu^2\widetilde{\Theta}t/2}},\\
\theta(t,x)&\geq\widetilde{\Theta}/2\qquad (x\in[0,\pi]).
\end{aligned}
\end{equation}
\end{lemma}

\begin{proof}
We give the analytic construction, including the estimates needed to pass from the modal equations to a classical solution. The constants in the proof may depend only on $\mu$, $\widetilde{\Theta}$, and $N$. Choose $N_0$ large enough for the spectral estimates of Lemmas~\ref{high-frequency-spectrum} and~\ref{refined-spectrum} to hold for every $n\geq N_0$. Fix $N\geq N_0$.

\begingroup
For this $N$, define
\[
X\mathrel{:=}\left\{U=(u,v,\xi)\;:\;
\begin{array}{l}
U\in H^3_1(\mathbb T)\times H^2_1(\mathbb T)\times H^2_1(\mathbb T),\\
u,v,\xi\text{ are real-valued},\\
u,v\text{ are odd},\quad \xi\text{ is even},\quad \widehat{\xi}(0)=0,\\
\widehat{u}(k)=\widehat{v}(k)=\widehat{\xi}(k)=0
\quad\text{for every }k\in\mathbb Z\setminus N\mathbb Z
\end{array}
\right\}.
\]
For $U=(u,v,\xi)\in X$, set
\begin{equation*}
\|U\|_X\mathrel{:=}\bigl(\|u\|_{1,3}^2+\|v\|_{1,2}^2+\|\xi\|_{1,2}^2\bigr)^{1/2}.
\end{equation*}
Here the norms $\|\cdot\|_{1,s}$ are defined in \eqref{analytic-fourier-norm}.
The defining conditions make $X$ a closed real subspace of the product space, so $X$ is a real Banach space.

\par\endgroup

\begingroup
\smallskip\noindent\emph{The linear profile.}
For $n\geq N$, set
\[
h_n\mathrel{:=}-\frac{\mu n}{\lambda_{+,n}^2+n^2}
=\frac{\lambda_{+,n}+n^2}{\mu\widetilde{\Theta}n\lambda_{+,n}}.
\]
The equality follows from $p_n(\lambda_{+,n})=0$.
Lemma~\ref{high-frequency-spectrum} gives $|\lambda_{+,n}|=n+O(n^{-1})$. By \eqref{alpha-refinement} and \eqref{spectral-gaps-profile} in Lemma~\ref{refined-spectrum}, we have $\beta_n\geq n/2$ and $\alpha_n>\mu^2\widetilde{\Theta}/2$ for sufficiently large $n$. Thus $|\lambda_{+,n}^2+n^2|\geq 2\alpha_n\beta_n\geq \mu^2\widetilde{\Theta}n/2$, since $\operatorname{Im}(\lambda_{+,n}^2+n^2)=-2\alpha_n\beta_n$. It follows that $|h_n|\leq C$ and $|\lambda_{+,n}h_n|\leq Cn$.

Define
\begin{equation}\label{linear-profile-definition}
\begin{aligned}
\zeta_\varepsilon(t,x)&:=\varepsilon\sum_{j=1}^\infty
e^{-N^2 4^j}
\operatorname{Re}\bigl(e^{\lambda_{+,N2^j}t+i\varphi_j}\bigr)\cos(N2^jx),\\
u_L(t,x)&\mathrel{:=}\varepsilon\sum_{j=1}^{\infty}e^{-N^2 4^j}
\operatorname{Re}\bigl(h_{N2^j}e^{\lambda_{+,N2^j}t+i\varphi_j}\bigr)
\sin(N2^jx),\\
Y(t)&\mathrel{:=}(u_L(t),\partial_tu_L(t),\zeta_\varepsilon(t)).
\end{aligned}
\end{equation}
The identities $(\lambda_{+,n}^2+n^2)h_n=-\mu n$ and
$\lambda_{+,n}+n^2=\mu\widetilde{\Theta}n\lambda_{+,n}h_n$ show mode by mode that $Y$ solves the linearized system~\eqref{linearized-system}. The factor $e^{-N^2 4^j}$ ensures differentiability of $u_L$ and $\zeta_\varepsilon$, and \eqref{spectral-gaps-profile} gives
\begin{equation}\label{linear-profile-bound}
\sup_{t\geq0}e^{\mu^2\widetilde{\Theta}t/2}\|Y(t)\|_X\leq C_0\varepsilon,
\end{equation}
where $C_0$ is finite and independent of the phases, since all phase factors have unit modulus.
\par\endgroup

\begingroup
\smallskip\noindent\emph{The zero-mean equation and its nonlinearity.}
For any $w\in L^1(\mathbb T)$ set $\langle w\rangle:=\frac1{2\pi}\int_0^{2\pi}w\,\mathrm{d}x$ and $\mathcal Pw:=w-\langle w\rangle$. For $U=(u,v,\xi)\in X$ define
\[
M(U)\mathrel{:=}-\frac1{2\pi}\int_0^\pi(v^2+u_x^2)\,\mathrm{d}x.
\]
Set
\[
\mathcal N(U)\mathrel{:=}\mu\mathcal P[(\xi+M(U))v_x].
\]
For $U\in X$, the function $\mathcal N(U)$ is even, has zero mean, and has Fourier support in $N\mathbb Z$.

By Lemma~\ref{analytic-algebra}, estimate~\eqref{analytic-algebra-profile} holds for $s>1/2$.
Also, $\|v_x\|_{1,1}\leq C\|U\|_X$, while
\begin{equation}\label{profile-mean-bounds}
|M(U)|\leq C\|U\|_X^2,
\qquad |M(U)-M(V)|\leq C(\|U\|_X+\|V\|_X)\|U-V\|_X.
\end{equation}
Consequently, on the unit ball of $X$,
\begin{equation}\label{nonlinearity-profile-bounds}
\begin{aligned}
\|\mathcal N(U)\|_{1,1}&\leq C\|U\|_X^2,\\
\|\mathcal N(U)-\mathcal N(V)\|_{1,1}
&\leq C(\|U\|_X+\|V\|_X)\|U-V\|_X.
\end{aligned}
\end{equation}
Here $\mathcal P$ removes only the zero Fourier coefficient and is contractive in the analytic norm. In particular, the term $M(U)v_x$ is cubic and obeys the displayed quadratic and Lipschitz bounds on the unit ball.
\par\endgroup

\smallskip\noindent\emph{Spectral projections and recovery of one derivative.}
\begingroup
Let $G\in H^1_1(\mathbb T)$ be real-valued, even, have zero mean, and have Fourier support in $N\mathbb Z$. Its cosine expansion is
\[
G(x)=\sum_{n\in N\mathbb N}G_n\cos(nx).
\]
We define $H_{\mathrm{osc}}(r)G$ for $r\in\mathbb R$ and $H_{\mathrm{par}}(r)G$ for $r>0$ by
\begin{equation}\label{profile-evolution-definitions}
\begin{aligned}
(H_{\mathrm{osc}}(r)G)(x)
&:=\sum_{n\in N\mathbb N}
\bigl(e^{r\lambda_{+,n}}\Pi_{+,n}
+e^{r\lambda_{-,n}}\Pi_{-,n}\bigr)e_3G_n
\cdot\begin{pmatrix}\sin(nx)/n\\\sin(nx)\\\cos(nx)\end{pmatrix},\\[2mm]
(H_{\mathrm{par}}(r)G)(x)
&:=\sum_{n\in N\mathbb N}e^{r\lambda_n}\Pi_ne_3G_n
\cdot\begin{pmatrix}\sin(nx)/n\\\sin(nx)\\\cos(nx)\end{pmatrix}.
\end{aligned}
\end{equation}
Here $\cdot$ denotes componentwise multiplication of the two column vectors. Thus the direction $e_3$ is included in the definitions, and the argument of each operator is the scalar function $G$.

For $r>0$, \eqref{spectral-gaps-profile} and \eqref{spectral-forcing-profile} give
\[
\begin{aligned}
\left|\bigl(e^{-r\lambda_{+,n}}\Pi_{+,n}
+e^{-r\lambda_{-,n}}\Pi_{-,n}\bigr)e_3\right|
&\leq C e^{3\mu^2\widetilde{\Theta} r/4}n^{-1},\\
|e^{r\lambda_n}\Pi_ne_3|
&\leq C e^{-(\mu^2\widetilde{\Theta}+1)r}e^{-n^2r/2}.
\end{aligned}
\]
Using $\langle n\rangle/n\leq\sqrt2$ and $\sup_{n\geq1}\langle n\rangle e^{-n^2r/2}\leq Cr^{-1/2}$, we have
\begin{equation}\label{profile-semigroup-bounds}
\begin{aligned}
\|H_{\mathrm{osc}}(-r)G\|_X
&\leq C e^{3\mu^2\widetilde{\Theta} r/4}\|G\|_{1,1},\\
\|H_{\mathrm{par}}(r)G\|_X
&\leq C r^{-1/2}e^{-(\mu^2\widetilde{\Theta}+1)r}\|G\|_{1,1}.
\end{aligned}
\end{equation}
\par\endgroup
\smallskip\noindent\emph{The fixed point.}
\begingroup
Define the Banach space
\[
\mathcal B:=\left\{\Psi\in C([0,\infty);X):
\sup_{t\geq0}e^{\mu^2\widetilde{\Theta}t/2}\|\Psi(t)\|_X<\infty\right\}
\]
with norm
\[
\|\Psi\|_{\mathcal B}:=\sup_{t\geq0}e^{\mu^2\widetilde{\Theta}t/2}\|\Psi(t)\|_X.
\]
\endgroup For $\Psi\in\mathcal B$, define
\begin{equation}\label{profile-fixed-point}
(\mathcal W\Psi)(t)\mathrel{:=}Y(t)
-\int_t^\infty H_{\mathrm{osc}}(t-s)\mathcal N(\Psi(s))\,\mathrm{d}s
+\int_0^t H_{\mathrm{par}}(t-s)\mathcal N(\Psi(s))\,\mathrm{d}s.
\end{equation}
Here $Y$ is defined in \eqref{linear-profile-definition}.
The first integral imposes a terminal condition on the oscillatory component, and the second imposes zero correction at $t=0$ on the fast component. Suppose $\|\Psi\|_{\mathcal B}\leq R\leq1$. By \eqref{nonlinearity-profile-bounds},
$\|\mathcal N(\Psi(s))\|_{1,1}\leq CR^2{e^{-\mu^2\widetilde{\Theta}s}}$. The bounds \eqref{profile-semigroup-bounds} yield
\begin{equation}\label{profile-integral-estimates}
\begin{aligned}
\left\|\int_t^\infty H_{\mathrm{osc}}(t-s)\mathcal N(\Psi(s))\,\mathrm{d}s\right\|_X
&\leq CR^2{e^{-\mu^2\widetilde{\Theta}t}}\int_0^\infty {e^{-\mu^2\widetilde{\Theta}r/4}}\,\mathrm{d}r,\\
\left\|\int_0^t H_{\mathrm{par}}(t-s)\mathcal N(\Psi(s))\,\mathrm{d}s\right\|_X
&\leq CR^2{e^{-\mu^2\widetilde{\Theta}t}}\int_0^t r^{-1/2}e^{-r}\,\mathrm{d}r.
\end{aligned}
\end{equation}
Both integrals converge in $X$. Strong continuity follows by approximating the Fourier multipliers with finitely many modes and applying dominated convergence with the displayed integrable majorants, also at $t=0$. Thus $\mathcal W$ maps $\mathcal B$ into itself.

Using $\|Y\|_{\mathcal B}\leq C_0\varepsilon$ from \eqref{linear-profile-bound}, we obtain
\[
\|\mathcal W\Psi\|_{\mathcal B}\leq C_0\varepsilon+CR^2,
\qquad
\|\mathcal W\Psi-\mathcal W\Phi\|_{\mathcal B}
\leq CR\|\Psi-\Phi\|_{\mathcal B}
\]
when $\Psi,\Phi$ belong to the radius-$R$ ball. Set $R\mathrel{:=}2C_0\varepsilon$ and decrease $\varepsilon_0$ so that $R\leq1$ and $CR\leq1/2$ for both bounds. The contraction theorem gives a fixed point $\Psi=\mathcal W\Psi$. Denote the components of the fixed point by $u,v,\xi$, so that $\Psi(t)=(u(t),v(t),\xi(t))$. Combining \eqref{profile-integral-estimates} with \eqref{linear-profile-bound}, we obtain, for every $t\geq0$,
\begin{equation}\label{profile-X-remainder}
\|\Psi(t)\|_X\leq C\varepsilon {e^{-\mu^2\widetilde{\Theta}t/2}},
\qquad \|\Psi(t)-Y(t)\|_X\leq C\varepsilon^2{e^{-\mu^2\widetilde{\Theta}t}}.
\end{equation}

\smallskip\noindent\emph{The PDE, energy, and temperature bounds.}
\begingroup
The components have the Fourier expansions
\[
u=\sum_{n\in N\mathbb N}A_n(t)\sin(nx),\qquad
v=\sum_{n\in N\mathbb N}v_n(t)\sin(nx),\qquad
\xi=\sum_{n\in N\mathbb N}b_n(t)\cos(nx).
\]
Similarly, expand the nonlinear term as
\[
\mathcal N(\Psi(t))(x)=\sum_{n\in N\mathbb N}\mathcal N_n(\Psi(t))\cos(nx).
\]
For a fixed $n\in N\mathbb N$, set $z_n(t):=(nA_n(t),v_n(t),b_n(t))^{\mathsf T}$. Taking the $n$th Fourier coefficients in \eqref{profile-fixed-point} and using the definitions of $Y$ in \eqref{linear-profile-definition} and of $H_{\mathrm{osc}},H_{\mathrm{par}}$ in \eqref{profile-evolution-definitions}, we obtain
\[
\begin{aligned}
z_n(t)
&=\frac2\pi\int_0^\pi
\bigl(nu_L(t,x)\sin(nx),\partial_tu_L(t,x)\sin(nx),
\zeta_\varepsilon(t,x)\cos(nx)\bigr)^{\mathsf T}\,\mathrm dx\\
&\quad-\int_t^\infty\bigl(e^{\lambda_{+,n}(t-s)}\Pi_{+,n}
+e^{\lambda_{-,n}(t-s)}\Pi_{-,n}\bigr)e_3\mathcal N_n(\Psi(s))\,\mathrm ds\\
&\quad+\int_0^t e^{\lambda_n(t-s)}\Pi_ne_3\mathcal N_n(\Psi(s))\,\mathrm ds.
\end{aligned}
\]
The function $\mathcal N_n(\Psi(t))$ is continuous, since $\Psi$ is continuous in $X$ and $\mathcal N$ is locally Lipschitz from $X$ to $H^1_1(\mathbb T)$. Moreover, \eqref{nonlinearity-profile-bounds} and \eqref{profile-X-remainder} give $|\mathcal N_n(\Psi(s))|\leq C_n\varepsilon^2e^{-\mu^2\widetilde\Theta s}$. Consequently, for $0\leq t\leq s$, we have
\[
\left|\bigl(e^{\lambda_{+,n}(t-s)}\Pi_{+,n}
+e^{\lambda_{-,n}(t-s)}\Pi_{-,n}\bigr)e_3\mathcal N_n(\Psi(s))\right|
\leq C_n\varepsilon^2e^{-(\mu^2\widetilde\Theta-\alpha_n)s}.
\]
The same estimate holds for the time derivative. This is integrable because $\alpha_n<\mu^2\widetilde\Theta$, so Leibniz's rule gives
\[
\begin{aligned}
&\frac{\mathrm d}{\mathrm dt}\left[-\int_t^\infty
 e^{\lambda_{\pm,n}(t-s)}\Pi_{\pm,n}e_3\mathcal N_n(\Psi(s))\,\mathrm ds\right]\\
&\quad=\Pi_{\pm,n}e_3\mathcal N_n(\Psi(t))
-\int_t^\infty\lambda_{\pm,n}e^{\lambda_{\pm,n}(t-s)}
 \Pi_{\pm,n}e_3\mathcal N_n(\Psi(s))\,\mathrm ds.
\end{aligned}
\]
Similarly,
\[
\begin{aligned}
&\frac{\mathrm d}{\mathrm dt}\left[\int_0^t e^{\lambda_n(t-s)}\Pi_ne_3\mathcal N_n(\Psi(s))\,\mathrm ds\right]\\
&\quad=\Pi_ne_3\mathcal N_n(\Psi(t))
+\int_0^t\lambda_ne^{\lambda_n(t-s)}\Pi_ne_3\mathcal N_n(\Psi(s))\,\mathrm ds.
\end{aligned}
\]
Using $B_n\Pi_{\pm,n}=\lambda_{\pm,n}\Pi_{\pm,n}$, $B_n\Pi_n=\lambda_n\Pi_n$, and $\Pi_{+,n}+\Pi_{-,n}+\Pi_n=I$, we obtain
\begin{equation}\label{profile-modal-equation}
z_n'=B_nz_n+e_3\mathcal N_n(\Psi(t))
\end{equation}
for $t\geq0$.
\endgroup

\begingroup
For every fixed integer $r\geq0$, the six series
\[
\begin{aligned}
&\sum_{n\in N\mathbb N}A_n(t)\,\partial_x^r\sin(nx),
&&\sum_{n\in N\mathbb N}A_n'(t)\,\partial_x^r\sin(nx),\\
&\sum_{n\in N\mathbb N}v_n(t)\,\partial_x^r\sin(nx),
&&\sum_{n\in N\mathbb N}v_n'(t)\,\partial_x^r\sin(nx),\\
&\sum_{n\in N\mathbb N}b_n(t)\,\partial_x^r\cos(nx),
&&\sum_{n\in N\mathbb N}b_n'(t)\,\partial_x^r\cos(nx)
\end{aligned}
\]
converge absolutely and uniformly on $[0,\infty)\times\mathbb T$. For the spatial derivatives in the first column, this follows from the boundedness of $\Psi:[0,\infty)\to X$ and {\eqref{analytic-embedding-profile}}. Together with the boundedness of $t\mapsto\mathcal N(\Psi(t))$ from $[0,\infty)$ into $H^1_1(\mathbb T)$, equation~\eqref{profile-modal-equation}, and the bound $\|B_n\|\leq C(1+n^2)$, this also gives convergence of the series in the second column. The series in the first column represent $\partial_x^r u$, $\partial_x^r v$, and $\partial_x^r\xi$, respectively, and those in the second column represent their time derivatives. Multiplying \eqref{profile-modal-equation} from the left by the row vectors $(\sin(nx)/n,0,0)$, $(0,\sin(nx),0)$, and $(0,0,\cos(nx))$, respectively, and summing over $n\in N\mathbb N$, we obtain
\endgroup
\[
u_t=v,\qquad v_t=u_{xx}+\mu\xi_x,
\qquad \xi_t=\xi_{xx}+\mu\widetilde{\Theta}v_x
+\mu\mathcal P[(\xi+M(\Psi(t)))v_x].
\]
These are classical identities. The sine and cosine expansions give $u=v=0$ and $\xi_x=0$ at $x=0,\pi$.

Differentiating the mechanical energy and integrating by parts, using these boundary conditions, gives
\[
\frac{\mathrm{d}}{\mathrm{d}t}\frac12\int_0^\pi(v^2+u_x^2)\,\mathrm{d}x
=-\mu\int_0^\pi\xi v_x\,\mathrm{d}x.
\]
Consequently $M'(\Psi(t))=\mu\langle\xi v_x\rangle
=\mu\langle(\xi+M(\Psi(t)))v_x\rangle$, since $\langle v_x\rangle=0$. We now define $\theta(t,x):=\widetilde\Theta+\xi(t,x)+M(\Psi(t))$. Adding this scalar equation to the equation for $\xi$ yields
$\theta_t-\theta_{xx}=\mu\theta u_{tx}$; the equation for $v_t$ gives
$u_{tt}-u_{xx}=\mu\theta_x$. Moreover,
\[
\frac12\int_0^\pi(v^2+u_x^2)\,\mathrm{d}x
+\int_0^\pi\theta(t,x)\,\mathrm{d}x
=\frac12\int_0^\pi(v^2+u_x^2)\,\mathrm{d}x
+\pi\widetilde{\Theta}+\pi M(\Psi(t))
=\pi\widetilde{\Theta}.
\]
{By \eqref{analytic-embedding-profile} with $r=0$,} \eqref{profile-X-remainder}, and \eqref{profile-mean-bounds},
\[
\|\theta(t)-\widetilde{\Theta}-\zeta_\varepsilon(t)\|_{L^\infty}
\leq C\|\Psi(t)-Y(t)\|_X+C|M(\Psi(t))|
\leq C\varepsilon^2{e^{-\mu^2\widetilde{\Theta}t}}.
\]
The remaining decay bound in \eqref{profile-remainder} follows from \eqref{profile-X-remainder} and the same embedding. Taking $\varepsilon_0$ smaller if needed ensures $\|\theta(t)-\widetilde{\Theta}\|_{L^\infty}\leq\widetilde{\Theta}/2$ for all $t\geq0$. Hence $\theta(t,x)\geq\widetilde\Theta/2>0$ for every $t\geq0$ and $x\in[0,\pi]$, giving a uniform positive lower bound for the temperature. Lemma~\ref{analytic-extension} gives a common strip of spatial analyticity and analytic initial data; the boundary compatibility follows from the sine and cosine expansions. This proves the lemma.
\end{proof}

\section{Proof of unbounded spatial sign changes}\label{section-signchanges-proof}
{In this final section, we prove Theorem~\ref{signchanges}. The solution has already been constructed in Lemma~\ref{nonlinear-profile}. It remains to choose suitable temporal phases using Lemma~\ref{phase-choice} and to show that the resulting solution satisfies the assertions of Theorem~\ref{signchanges}.}

\begingroup
\begin{proof}[Proof of Theorem~\ref{signchanges}]
Fix $\mu>0$ and $\widetilde{\Theta}>0$ as in the theorem. {Let us take $N_0$ as in Lemma~\ref{nonlinear-profile}.}
{Choose an integer $N\geq N_0$ sufficiently large that, for every $n\geq N$, we have}
\begin{equation}\label{oscillation-alpha-bounds}
\frac{{0.4}\mu^2\widetilde\Theta(\mu^2\widetilde\Theta-1)}{n^2}\leq\alpha_n-{\frac{\mu^2\widetilde{\Theta}}2}\leq\frac{{0.6}\mu^2\widetilde\Theta(\mu^2\widetilde\Theta-1)}{n^2}.
\end{equation}
{Such an $N$ exists by \eqref{alpha-refinement}.}

\begingroup
For each $l\geq1$, set $\varphi_{2l-1}:=0$ and choose $\varphi_{2l}:=\psi$ by applying Lemma~\ref{phase-choice} with
$\omega=\beta_{N2^{2l-1}}$ and $\nu=\beta_{N2^{2l}}$.
Both frequencies are positive by Lemma~\ref{high-frequency-spectrum}. Thus, for each $l\geq1$, there exists $d_l>0$ such that
\begin{equation}\label{paired-phases}
\max\bigl\{|\cos(\beta_{N2^{2l-1}}t)|,
|\cos(\beta_{N2^{2l}}t+\varphi_{2l})|\bigr\}
\geq d_l(1+t)^{-2}\qquad(t\geq0).
\end{equation}
\endgroup
{With these phases fixed, we apply Lemma~\ref{nonlinear-profile} for a sufficiently small $\varepsilon>0$.} The resulting solution has the required energy, positivity, spatial analyticity, and uniform convergence. Moreover,
\begin{equation}\label{oscillation-remainder}
\|{\theta(t)-\widetilde\Theta}-\zeta_\varepsilon(t)\|_{L^\infty(0,\pi)}
\leq C\varepsilon^2{e^{-\mu^2\widetilde{\Theta}t}}\qquad(t\geq0).
\end{equation}

\smallskip\noindent\emph{The number of sign changes tends to infinity at all times.}
Fix an arbitrary integer $K\geq0$ and define
\[
{\eta_K:=\min\bigl(\{\mu^2\widetilde\Theta\}\cup\{\alpha_{N2^j}:N2^j\leq K\}\bigr).}
\]
\begingroup
Inequality \eqref{oscillation-alpha-bounds} entails $\eta_K>\mu^2\widetilde\Theta/2$. Recall from \eqref{linear-profile-definition} that
\[
\begin{aligned}
\zeta_\varepsilon(t,x)
&=\varepsilon\sum_{j=1}^\infty e^{-N^2 4^j}
\operatorname{Re}\bigl(e^{\lambda_{+,N2^j}t+i\varphi_j}\bigr)\cos(N2^jx)\\
&=\varepsilon\sum_{j=1}^\infty e^{-N^2 4^j-\alpha_{N2^j}t}
\cos(\beta_{N2^j}t+\varphi_j)\cos(N2^jx).
\end{aligned}
\]
\endgroup
Orthogonality of the cosine functions gives $I_0(\zeta_\varepsilon(t))=0$ and, for $k\geq1$,
\begingroup
\begin{equation}\label{profile-cosine-moments}
I_k(\zeta_\varepsilon(t))=
\begin{cases}
\displaystyle\frac{\varepsilon}{2}e^{-k^2-\alpha_kt}
\cos(\beta_kt+\varphi_j),&k=N2^j\text{ for some }j,\\
0,&k\notin\{N2^m:m\geq1\}.
\end{cases}
\end{equation}
\endgroup
\begingroup
For $0\leq k\leq K$, the moment $I_k(\zeta_\varepsilon(t))$ vanishes unless $k=N2^j$ for some $j\geq1$. In the latter case, $\alpha_k\geq\eta_K$ by the definition of $\eta_K$. Since $e^{-k^2}\leq1$ and $|\cos(\beta_kt+\varphi_j)|\leq1$, \eqref{profile-cosine-moments} therefore gives
\[
\max_{0\leq k\leq K}|I_k(\zeta_\varepsilon(t))|
\leq\frac\varepsilon2 e^{-\eta_Kt}.
\]
Moreover, $|I_k(f)|\leq\|f\|_{L^\infty(0,\pi)}$ by \eqref{cosine-moments}.
Applying this to $f={\theta(t)-\widetilde\Theta}-\zeta_\varepsilon(t)$ and using \eqref{oscillation-remainder}, we obtain, for $t\geq0$,
\begin{equation}\label{low-moment-decay}
\begin{aligned}
\max_{0\leq k\leq K}|I_k({\theta(t)-\widetilde\Theta})|
&\leq\max_{0\leq k\leq K}|I_k(\zeta_\varepsilon(t))|
+\|{\theta(t)-\widetilde\Theta}-\zeta_\varepsilon(t)\|_{L^\infty(0,\pi)}\\
&\leq\frac\varepsilon2 e^{-\eta_Kt}
+C\varepsilon^2e^{-\mu^2\widetilde\Theta t}
\leq C e^{-\eta_Kt}.
\end{aligned}
\end{equation}
\endgroup
This also covers $K<2N$, when the set in the definition of $\eta_K$ contains only {$\mu^2\widetilde{\Theta}$}.

\begingroup
Because $\alpha_n\to\mu^2\widetilde\Theta/2$ (see \eqref{alpha-refinement}), there exists an integer $l\geq1$ such that $N2^{2l-1}>K$ and $N2^{2l}>K$, and
\[
\alpha_*:=\max\{\alpha_{N2^{2l-1}},\alpha_{N2^{2l}}\}
<\eta_K\leq\mu^2\widetilde\Theta.
\]
Applying \eqref{paired-phases} with this $l$ and using \eqref{profile-cosine-moments}, we obtain
\[
\max\{|I_{N2^{2l-1}}(\zeta_\varepsilon(t))|,|I_{N2^{2l}}(\zeta_\varepsilon(t))|\}
\geq\frac{\varepsilon d_l}{2}e^{-N^2 4^{2l}}(1+t)^{-2}e^{-\alpha_*t}.
\]
By \eqref{oscillation-remainder}, for $k\in\{N2^{2l-1},N2^{2l}\}$ and sufficiently large $t$, we have
\[
\begin{aligned}
|I_k({\theta(t)-\widetilde\Theta})-I_k(\zeta_\varepsilon(t))|
&=|I_k({\theta(t)-\widetilde\Theta}-\zeta_\varepsilon(t))|
\leq\|{\theta(t)-\widetilde\Theta}-\zeta_\varepsilon(t)\|_{L^\infty(0,\pi)}\\
&\leq C\varepsilon^2e^{-\mu^2\widetilde\Theta t}
\leq\frac{\varepsilon d_l}{4}e^{-N^2 4^{2l}}(1+t)^{-2}e^{-\alpha_*t}.
\end{aligned}
\]
The last inequality follows from $\alpha_*<\mu^2\widetilde\Theta$. Consequently, for sufficiently large $t$,
\begin{equation}\label{high-moment-lower-bound}
\max\{|I_{N2^{2l-1}}({\theta(t)-\widetilde\Theta})|,|I_{N2^{2l}}({\theta(t)-\widetilde\Theta})|\}
\geq\frac{\varepsilon d_l}{4}e^{-N^2 4^{2l}}(1+t)^{-2}e^{-\alpha_*t}.
\end{equation}
If $\mathfrak z({\theta(t,\cdot)-\widetilde\Theta})\leq K$ at a time $t$, then Lemma~\ref{moment-bound-signchanges}, applied to the analytic function ${\theta(t,\cdot)-\widetilde\Theta}$ with $(K,N2^{2l-1})$ and $(K,N2^{2l})$, gives
\[
\max\{|I_{N2^{2l-1}}({\theta(t)-\widetilde\Theta})|,|I_{N2^{2l}}({\theta(t)-\widetilde\Theta})|\}
\leq C\max_{0\leq k\leq K}|I_k({\theta(t)-\widetilde\Theta})|
\leq Ce^{-\eta_Kt},
\]
where the last inequality follows from \eqref{low-moment-decay}, and $C$ depends on $K$ and the fixed index $l$, but not on $t$. Combining this with \eqref{high-moment-lower-bound}, for sufficiently large such $t$ we would have
\[
\frac{\varepsilon d_l}{4}e^{-N^2 4^{2l}}
\leq C(1+t)^2e^{-(\eta_K-\alpha_*)t}.
\]
The left-hand side is a fixed positive number, whereas the right-hand side tends to zero because $\eta_K>\alpha_*$. This gives a contradiction, and hence $\mathfrak z({\theta(t,\cdot)-\widetilde\Theta})>K$ for sufficiently large $t$. Since $K$ was arbitrary, this gives
\begin{equation}\label{oscillation-full-limit}
\lim_{t\to\infty}\mathfrak z({\theta(t,\cdot)-\widetilde\Theta})=+\infty.
\end{equation}
Moreover, the third inequality in \eqref{profile-remainder} gives the lower bound $\theta(t,x)\geq\widetilde\Theta/2>0$ for every $t\geq0$ and $x\in[0,\pi]$.
\par\endgroup

\smallskip\noindent\emph{There are only finitely many zeros at each finite time.}
{To prove this, we first show that $\theta(t,\cdot)-\widetilde\Theta\not\equiv0$ for every $t\in[0,\infty)$.} Since $\theta\geq\widetilde{\Theta}/2$ and the solution is classical, we may define
$\mathcal S(t)\mathrel{:=}\int_0^\pi\log\theta(t,x)\,\mathrm{d}x$. Dividing the heat equation by $\theta$ and integrating by parts, using $\theta_x=0$ and $u_t=0$ at the endpoints, yields
\[
\mathcal S'(t)=\int_0^\pi|\partial_x\log\theta(t,x)|^2\,\mathrm{d}x\geq0.
\]
On the other hand, Jensen's inequality and conservation of total energy give
\begin{equation}\label{oscillation-entropy-bound}
\mathcal S(t)\leq\pi\log\left(\frac1\pi\int_0^\pi\theta(t,x)\,\mathrm{d}x\right)
\leq\pi\log\widetilde{\Theta}.
\end{equation}
If ${\theta(t_0,\cdot)-\widetilde\Theta}\equiv0$ at some finite $t_0\geq0$, then $\mathcal S(t_0)=\pi\log\widetilde{\Theta}$. {Monotonicity of $\mathcal S$ and \eqref{oscillation-entropy-bound} give, for every $t\geq t_0$,}
\[
{\mathcal S(t)=\pi\log\left(\frac1\pi\int_0^\pi\theta(t,x)\,\mathrm{d}x\right)=\pi\log\widetilde\Theta.}
\]
{Since $\log$ is strictly concave on $(0,\infty)$, equality in Jensen's inequality implies that $\theta(t,\cdot)$ is constant almost everywhere (see \cite[Theorem~1.7, p.~6]{KhanEtAl} applied to $-\log$). By continuity, $\theta(t,\cdot)$ is constant on $[0,\pi]$. The second equality gives $\theta(t,\cdot)\equiv\widetilde\Theta$.} {Hence $\mathfrak z(\theta(t,\cdot)-\widetilde\Theta)=0$ for every $t\geq t_0$, contradicting \eqref{oscillation-full-limit}.} Therefore ${\theta(t,\cdot)-\widetilde\Theta}\not\equiv0$ {for every $t\in[0,\infty)$.}

By Lemma~\ref{nonlinear-profile}, ${\theta(t,\cdot)-\widetilde\Theta}$ is analytic in a neighborhood of the compact interval $[0,\pi]$. If it had infinitely many zeros there, they would have an accumulation point in that neighborhood, forcing ${\theta(t,\cdot)-\widetilde\Theta}\equiv0$ by the identity theorem. Thus it has only finitely many zeros at each finite time. All assertions of Theorem~\ref{signchanges} follow.
\end{proof}
\par\endgroup

\begin{remark}[Spatial extrema]
The construction also gives an unbounded number of strict interior extrema of the temperature. Indeed, the number of distinct interior zeros of ${\theta(t,\cdot)-\widetilde\Theta}$ is at least $\mathfrak z({\theta(t,\cdot)-\widetilde\Theta})$. Between consecutive zeros, the nonzero analytic function ${\theta(t,\cdot)-\widetilde\Theta}$ has a nonzero interior extremum; it is strict because a nonconstant analytic function cannot take the same value at an accumulating sequence of points. Thus the number of strict interior extrema tends to infinity as $t\to\infty$.
\end{remark}

\section*{Data availability statement}
Data sharing is not applicable to this article as no datasets were generated or analysed during the current study.

\section*{AI disclosure}
This paper was prepared with substantial assistance from GPT-6.2 Astra (OpenAI). Its contribution went far beyond linguistic or editorial assistance. In particular, both the idea of the Lyapunov functional and the construction of the counterexample originated from GPT. In the authors' view, had such an intellectual contribution been made by a human researcher, it would have warranted co-authorship. The authors' contribution consisted in preparing and editing the manuscript and presenting the mathematical proofs in a rigorous, clear, and comprehensible form. The authors take full responsibility for the mathematical correctness and the final content of the paper.

\end{document}